\documentclass[11pt,twoside, reqno]{article}

\usepackage{amssymb}
\usepackage{amsmath}
\usepackage{mathrsfs}
\usepackage{amsthm}
\usepackage{txfonts}
\usepackage{color}

\usepackage[colorlinks=true, pdfstartview=FitV, linkcolor=blue, citecolor=blue, urlcolor=blue]{hyperref}

\allowdisplaybreaks

\hypersetup{pdftitle={Sharp Matrix-Weighted Estimates for Fractional Operators and Their Iterated Commutators beyond Calder¨®n¨CZygmund Theory},
 pdfauthor={Xiong Liu and Wenhua Wang}}

\def\rr{{\mathbb R}}
\def\rn{{\mathbb R}^n}
\def\zz{{\mathbb Z}}
\def\nn{{\mathbb N}}
\def\ccc{{\mathbb C}}
\def\lf{\left}
\def\r{\right}

\def\one{\mathbf{1}}

\def\ip#1#2{\langle #1,#2\rangle}

\newtheorem{theorem}{Theorem}[section]
\newtheorem{lemma}[theorem]{Lemma}

\newtheorem{proposition}[theorem]{Proposition}

\theoremstyle{definition}
\newtheorem{remark}{Remark}[section]

\newif\ifshowremarks
\showremarksfalse
\newif\ifshowyang
\showyangfalse

\numberwithin{equation}{section}

\begin{document}

\arraycolsep=1pt

\title{\Large\bf Sharp Matrix-Weighted Estimates of Fractional Operators and Their Iterated Commutators beyond Calder\'{o}n-Zygmund Theory
\footnotetext{\hspace{-0.35cm}
{\it 2020 Mathematics Subject Classification}.
{Primary 42B37; Secondary 42B20, 42B25, 47D06.}
\endgraf{\it Key words and phrases.} Fractional power, matrix weight, sparse
domination, commutator, Bloom weighted estimate.
\endgraf This work is supported by the National Natural Science Foundation of China (Grant No. 12601168), the Joint
Innovation Fund Project of Lanzhou Jiaotong University and Beijing Jiaotong University (Grant No. LH2026013),
the China Postdoctoral Science Foundation (Grant No. 2024M754159), and the  Postdoctoral Fellowship Program of CPSF (Grant Nos. GZB20230961, GZC20261666).
}}
\author{Xiong Liu and Wenhua Wang}
\date{  }
\maketitle

\vspace{-0.76cm}

\begin{center}
\begin{minipage}{13cm}\small
{\noindent{\bf Abstract.}
Let $L$ be a closed, densely defined operator of type
$\omega\in[0,\pi/2)$ on $L^2(\mathbb R^n)$ with a bounded
$H^\infty$ functional calculus. Assume that the semigroup $\{e^{-tL}\}_{t>0}$
satisfies the off-diagonal estimates of order $\kappa>0$ considered by Bui and Zheng
for some $1\leq p_0<q_0\leq\infty$. In this paper, for
$p_0<p<q<q_0$ and $\alpha=n(1/p-1/q)$, we establish sharp
matrix-weighted estimates for $L^{-\alpha/\kappa}$.
More precisely, let $1/a=1/p_0-1/p$ and $1/b=1/q-1/q_0$.
When $1<p_0<q_0<\infty$, we prove that
$$
 \|L^{-\alpha/\kappa}f\|_{L^q(X^q)}
 \leq C[X^b]_{A_{a',b}}^{1/b}\|f\|_{L^p(X^p)}
$$
and that the exponent $1/b$ is optimal even for $L=-\Delta_{\rn}$.
We also establish a  two weight  estimate without additional
$A_\infty$ assumptions. For the corresponding fractional
convex body sparse forms, the optimal exponent of
$[X^b]_{A_{a',b}}$ is $(1+\max\{a/q,b/p'\})/b$.
Furthermore, for $1<p_0<p<q<q_0<\infty$, we establish
Bloom-type estimates for iterated commutators of
$L^{-\alpha/\kappa}$ with scalar symbols and prove the
optimality of the powers of the matrix weight characteristics.}
\end{minipage}
\end{center}

{\small
\renewcommand{\baselinestretch}{0.88}\selectfont
\tableofcontents
}

\section{Introduction}\label{s1}
\subsection{Background and Motivation}
Let $0<\alpha<n$ and $1<p<n/\alpha$. For any bounded measurable
function $f$ with compact support in $\rn$, the fractional integral
$I_\alpha$ is defined by
\[
 I_\alpha f(x):=(-\Delta_{\rn})^{-\alpha/2}f(x)
 =c_{n,\alpha}\int_{\rn}\frac{f(y)}{|x-y|^{n-\alpha}}\,dy,
 \qquad x\in\rn.
\]
Let $1/q=1/p-\alpha/n$. A well-known result of Lacey, Moen, P\'erez
and Torres \cite{LMPT} states that, for any $\omega\in\mathscr A_{p,q}(\rn)$,
\begin{equation}\label{eq1class}
 \|I_\alpha f\|_{L^q(\omega^q)}
 \leq C [\omega]_{\mathscr A_{p,q}}^{(1-\alpha/n)\max\{1,\,p'/q\}}
             \|f\|_{L^p(\omega^p)},
\end{equation}
where
\[
 [\omega]_{\mathscr A_{p,q}}:=\sup_Q
 \lf(\fint_Q [\omega(x)]^q\,dx\r)
 \lf(\fint_Q [\omega(y)]^{-p'}\,dy\r)^{q/p'}
\]
and the supremum is taken over all cubes $Q\subset\rn$ with sides
parallel to the coordinate axes. Moreover, the exponent of
$[\omega]_{\mathscr A_{p,q}}$ in \eqref{eq1class} is optimal.
For the one weight characterization of the boundedness of
$I_\alpha$, we refer to Muckenhoupt and Wheeden \cite{MW},
and for  two weight  characterizations via testing conditions
and sufficient conditions of bump type, to
\cite{Saw} and \cite{SW,Per,CM}, respectively.

When $\omega$ is replaced by a matrix weight $X$, the quantity
$\omega(x)/\omega(y)$ in the above characteristic is replaced by the
operator norm of $X(x)X(y)^{-1}$. In this case, even if the operator acts
on each component of a vector-valued function, an application of
\eqref{eq1class} to its components does not in general lead to the
desired estimate. Indeed, the eigenspaces of $X(x)$ may vary with $x$.
In connection with matrix-weighted Poincar\'e inequalities, Isralowitz
and Moen \cite{IM} established the boundedness of $I_\alpha$ and the
fractional maximal operator for matrix $A_{p,q}$ weights.
For a pair of matrix weights, Cruz-Uribe, Isralowitz and Moen
\cite{CIM} obtained sufficient conditions of bump type for the
boundedness of several operators, including $I_\alpha$.
By means of convex body domination, Cruz-Uribe, Laukkarinen and
Moen \cite{CLM} obtained quantitative matrix-weighted estimates
for $I_\alpha$ and its commutators.
Recently, Yang, Yuan and Zhang \cite[Theorem~1.1]{YYZ} obtained the matrix-weighted
analogue of \eqref{eq1class} with the same sharp exponent.
For the Hilbert transform, whose matrix-weighted boundedness
was studied in \cite{TV,Vol,BPW}, the sharp exponent of the
$A_2$ characteristic is $1$ in the scalar case \cite{Pet}
and $3/2$ in the matrix case \cite{NPTV,DPTV}.
For further matrix-weighted estimates, see \cite{WW}
for fractional operators, \cite{BYY,CYY,MX,YYZ25} for
Calder\'on--Zygmund operators and
\cite{BYYZ,CJQW,Isr20,LYY,WYZ} for maximal operators
and square functions.

For an operator $L$ satisfying \textup{(A1)} and \textup{(A2)}
below and $0<\alpha<n(1/p_0-1/q_0)$, we consider the fractional
power
\begin{equation}\label{eq1power}
 L^{-\alpha/\kappa}f
 :=\frac{1}{\Gamma(\alpha/\kappa)}
 \int_0^\infty t^{\alpha/\kappa}e^{-tL}f\,\frac{dt}{t},
\end{equation}
where $p_0,q_0$ and $\kappa$ are as in \textup{(A2)}.
If $L=-\Delta_{\rn}$ and $\kappa=2$, then $L^{-\alpha/\kappa}=I_\alpha$.
However, for general $L$, a pointwise upper bound for the kernel of
$e^{-tL}$ may be unavailable. In the absence of pointwise kernel
estimates, Bernicot, Frey and Petermichl \cite{BFP} established
bilinear sparse domination for a class of singular operators.
In their sparse forms, the averages of the two functions are taken
with exponents $p_0$ and $q_0'$, respectively, which leads to
weighted estimates in the range $p_0<p<q_0$.
For fractional powers, under suitable $L^{p_0}$-$L^{q_0}$
off-diagonal estimates, Bui and Zheng \cite{BZ} established  two weight
estimates for $L^{-\alpha/\kappa}$ and Bloom weighted estimates for its
iterated commutators. Their approach relies on a sparse domination
principle for fractional operators satisfying local weak type estimates.

To obtain matrix-weighted estimates for Calder\'on--Zygmund
operators, Nazarov, Petermichl, Treil and Volberg \cite{NPTV}
introduced convex body valued sparse operators.
Hyt\"onen \cite{Hyt} established an abstract principle for convex
body domination, while Laukkarinen \cite{Lau} obtained convex body
domination for a class of multi-scale operators and applied it to
the study of matrix-weighted estimates for these operators and
their commutators.

For the operators of order zero considered in \cite{BFP},
Kakaroumpas, Nguyen and Vardakis \cite{KNV} established matrix-weighted
estimates by means of bilinear convex body sparse domination.
The two exponents in their matrix weight condition are determined
by the lower and upper endpoints of the off-diagonal estimates.
In \cite[Section~5.4]{KNV}, the authors raised the question of
whether their estimates are sharp both qualitatively and
quantitatively. In the case of fractional powers, it is natural to
ask whether the estimates of Bui and Zheng admit matrix-weighted
analogues and, if so, whether the optimal exponent for the associated
sparse forms is also optimal for $L^{-\alpha/\kappa}$.

The main purpose of this paper is to answer these questions.
We shall see that the two optimal exponents are different whenever
$1<p_0<q_0<\infty$. To explain this difference, we observe that the
estimate of a general sparse form involves averages of both functions
over the same cube. For fractional powers, we obtain sharper estimates for
functions supported in small cubes. We obtain such
an estimate for both $e^{-tL}$ and $e^{-tL^*}$ by using the semigroup
property and the off-diagonal estimates at equal exponents.
Combining these estimates with a decomposition into chains of cubes,
as in \cite[Section~2.2]{YYZ}, we obtain a  two weight inequality which does not
involve the directional $A_\infty$ constants.

\subsection{Notation}
\hskip\parindent
In this paper, let $n,d\in\nn$, where
$\nn:=\{1,2,\ldots\}$. We set $\zz_+:=\{0\}\cup\nn$ and
$\rr_+:=(0,\infty)$. All cubes in $\rn$ are assumed to have
sides parallel to the coordinate axes. For any cube $Q$ and
$\lambda>0$, we denote by $\ell(Q)$ the side length of $Q$
and by $\lambda Q$ the cube concentric with $Q$ and of side
length $\lambda\ell(Q)$. For any measurable set $E\subseteq\rn$,
we denote by $\one_E$, $|E|$ and $E^c$ its characteristic
function, Lebesgue measure and complement, respectively.

For any $u\in[1,\infty]$, let $u'$ denote its conjugate
exponent, with the convention that $1/\infty:=0$. We write
$\|f\|_{u,E}:=\|f\one_E\|_u$ and, for $1\leq u<\infty$,
$M_uf:=[M(|f|^u)]^{1/u}$, where $M$ denotes the uncentered
Hardy--Littlewood maximal operator over cubes.
The inner product $\ip{\cdot}{\cdot}$ on $\ccc^d$ is linear
in the first variable. We use the same notation for the
integral pairing.

In what follows, $C$ denotes a positive constant which
may vary from line to line. Unless otherwise stated, it may
depend on the dimensions, the exponents, the order of the
commutator and the constants in the assumptions on the
operators, but is independent of the weights and the functions
under consideration. We write $A\lesssim B$ if $A\leq CB$,
and $A\sim B$ or $A\asymp B$ if $A\lesssim B$ and $B\lesssim A$.

\subsection{Main Results and Organization}
\hskip\parindent
 In this subsection, we assume that
\begin{equation}\label{range}
 \begin{gathered}
 1\leq p_0<p<q<q_0\leq\infty,\qquad
 \frac{\alpha}{n}=\frac1p-\frac1q,\qquad
 \frac1a:=\frac1{p_0}-\frac1p,\qquad
 \frac1b:=\frac1q-\frac1{q_0}.
 \end{gathered}
\end{equation}
From \eqref{range}, we deduce that
\begin{equation}\label{eq1rel}
 \frac1a+\frac1b
 =\frac1{p_0}-\frac1{q_0}-\frac{\alpha}{n}\in(0,1)
 \quad\text{and}\quad
 \frac1p+\frac1{q'}=1+\frac{\alpha}{n}.
\end{equation}
For any measurable set $E\subset\mathbb R^n$ with
$0<|E|<\infty$ and any $h\in L^1(E)$, we write
\[
 \fint_E h(x)\,dx:=\frac1{|E|}\int_E h(x)\,dx.
\]
For any measurable scalar- or vector-valued function $h$ on $E$, let
\[
 \langle h\rangle_{u,E}:=
 \begin{cases}
 \displaystyle
 \left(\fint_E |h(x)|^u\,dx\right)^{1/u},
 &1\leq u<\infty,\\[6pt]
 \displaystyle
 \operatorname*{ess\,sup}_{x\in E}|h(x)|,
 &u=\infty.
 \end{cases}
\]

A matrix weight is a measurable function
$U:\mathbb R^n\to\mathbb C^{d\times d}$ such that $U(x)$ is
Hermitian and positive definite for almost every $x\in\mathbb R^n$.
For $1\leq u<\infty$, we denote by $L^u(U^u)$ the space of all
measurable functions $f:\mathbb R^n\to\mathbb C^d$ such that
\[
 \|f\|_{L^u(U^u)}
 :=\left(\int_{\mathbb R^n}|U(x)f(x)|^u\,dx\right)^{1/u}
 <\infty.
\]
For any pair of matrix weights $U$ and $V$, we define the
 two weight  characteristic
\begin{equation}\label{mixed}
 K(U,V):=\sup_Q
 \left\{
 \fint_Q\left[
 \fint_Q\|V(x)U(y)^{-1}\|^a\,dy
 \right]^{b/a}dx
 \right\}^{1/b},
\end{equation}
where the supremum is taken over all cubes $Q\subset\mathbb R^n$
and $\|\cdot\|$ denotes the operator norm on $\mathbb C^d$.
By \eqref{eq1rel}, we have $1<a'<b<\infty$. Thus, for any matrix
weight $X$, it follows from \cite[Definition~6.1]{KNV} that
\begin{equation}\label{standard}
 [X^b]_{A_{a',b}}=[K(X,X)]^b.
\end{equation}
In particular, for any scalar weight $\omega$, we have
\[
 [\omega]_{\mathscr A_{a',b}}
 =[\omega^b]_{A_{a',b}}
 =[\omega^b]_{A_{1+b/a}}
 =K(\omega,\omega)^b.
\]
In the scalar case, taking $U=\mu$ and $V=\lambda$ in
\eqref{mixed}, we obtain
\[
 K(\mu,\lambda)
 =\sup_Q
 \left(\fint_Q\mu(y)^{-a}\,dy\right)^{1/a}
 \left(\fint_Q\lambda(x)^b\,dx\right)^{1/b}.
\]
By \eqref{eq1rel}, this is precisely the  two weight  characteristic
associated with the pair $(\mu^{-a},\lambda^b)$ in
\cite[Theorem~1.2]{BZ}.

Following Bui and Zheng \cite{BZ}, we impose the following
assumptions on $L$.
\begin{enumerate}
\item[\textup{(A1)}]
$L$ is a densely defined closed  operator of angle
$\omega\in[0,\pi/2)$ on $L^2(\mathbb R^n)$ and admits a bounded
$H^\infty$ functional calculus on $L^2(\mathbb R^n)$.

\item[\textup{(A2)}]
There exist $\kappa,\epsilon\in(0,\infty)$ such that, for any
$p_0\leq u\leq v\leq q_0$ and any nonnegative integer $k$, there
exists a positive constant $C_{u,v,k}$ such that the following
two estimates hold. For any $t>0$, we have
\begin{equation}\label{global}
 \|(tL)^ke^{-tL}\|_{L^u(\mathbb R^n)\to L^v(\mathbb R^n)}
 \leq C_{u,v,k}\,
 t^{-\frac{n}{\kappa}\left(\frac1u-\frac1v\right)}.
\end{equation}
Moreover, for any $t>0$, any cube $Q\subset\mathbb R^n$, any
integer $j\geq2$ and any $f\in L^u(\mathbb R^n)$ supported in
$3^jQ\setminus 3^{j-1}Q$, we have
\begin{equation}\label{ann}
 \begin{aligned}
 \big\langle (tL)^ke^{-tL}f\big\rangle_{v,Q}
 &\leq C_{u,v,k}
 \max\left\{
 \left(\frac{3^j\ell(Q)}{t^{1/\kappa}}\right)^n,
 \left(\frac{3^j\ell(Q)}{t^{1/\kappa}}\right)^{n/u}
 \right\}
 \left(1+\frac{t^{1/\kappa}}{\ell(Q)}\right)^{n/v}
 \left(1+\frac{3^j\ell(Q)}{t^{1/\kappa}}\right)^{-n-\epsilon}\\
 &\quad\times
 \langle f\rangle_{u,3^jQ\setminus 3^{j-1}Q}.
 \end{aligned}
\end{equation}
\end{enumerate}

For any bounded compactly supported functions $f$ and $g$ on
$\mathbb R^n$, we define \eqref{eq1power} in the sense of
duality by
\[
 \langle L^{-\alpha/\kappa}f,g\rangle
 :=\frac{1}{\Gamma(\alpha/\kappa)}
 \int_0^\infty t^{\alpha/\kappa}
 \langle e^{-tL}f,g\rangle\,\frac{dt}{t}.
\]
Notice that the above integral converges absolutely.
Indeed, by the uniform boundedness of $\{e^{-tL}\}_{t>0}$ on
$L^2(\mathbb R^n)$ and \eqref{global} with $k=0$, $u=p_0$
and $v=q_0$, we obtain
\begin{align*}
 \int_0^\infty t^{\alpha/\kappa}
 |\langle e^{-tL}f,g\rangle|\,\frac{dt}{t}\lesssim
 \|f\|_{L^2(\mathbb R^n)}\|g\|_{L^2(\mathbb R^n)}
 \int_0^1 t^{\alpha/\kappa}\,\frac{dt}{t}+
 \|f\|_{L^{p_0}(\mathbb R^n)}
 \|g\|_{L^{q_0'}(\mathbb R^n)}
 \int_1^\infty
 t^{\frac{\alpha-n(1/p_0-1/q_0)}{\kappa}}\,
 \frac{dt}{t}
 <\infty,
\end{align*}
where the last inequality follows from
$0<\alpha<n(1/p_0-1/q_0)$.
For $\mathbb C^d$-valued functions, $L^{-\alpha/\kappa}$ acts
componentwise.

Our first main result considers the quantitative matrix-weighted
estimates for the fractional power $L^{-\alpha/\kappa}$.

\begin{theorem}\label{main}

Let $p_0,p,q,q_0,\alpha,a$ and $b$ be as in \eqref{range}. Suppose that $L$ satisfies \textup{(A1)} and \textup{(A2)}.
Then the following assertions hold.
\begin{enumerate}
\item[\textup{(i)}]
Let $1<p_0<q_0<\infty$. If $U$ and $V$ are two matrix weights
such that $K(U,V)<\infty$, then, for any $f\in L^p(U^p)$, we have
\begin{equation}\label{two}
 \|L^{-\alpha/\kappa}f\|_{L^q(V^q)}
 \leq C K(U,V)\|f\|_{L^p(U^p)}.
\end{equation}
Moreover, the linear dependence on $K(U,V)$ in \eqref{two}
is optimal.

\item[\textup{(ii)}]
Let $1\leq p_0<q_0\leq\infty$. If $X$ is a matrix weight such
that $[X^b]_{A_{a',b}}<\infty$, then, for any $f\in L^p(X^p)$,
we have
\begin{equation}\label{one}
 \|L^{-\alpha/\kappa}f\|_{L^q(X^q)}
 \leq C[X^b]_{A_{a',b}}^{\beta_L}\|f\|_{L^p(X^p)},
\end{equation}
where
\begin{equation}\label{opsharp}
 \beta_L:=
 \begin{cases}
 \displaystyle\frac1b,
 &1<p_0<q_0<\infty,\\[6pt]
 \displaystyle\frac1b\left(1+\frac{p'}q\right),
 &p_0=1,\quad q_0<\infty,\\[6pt]
 \displaystyle 1-\frac{\alpha}{n},
 &p_0>1,\quad q_0=\infty,\\[6pt]
 \displaystyle\left(1-\frac{\alpha}{n}\right)
 \max\left\{1,\frac{p'}q\right\},
 &p_0=1,\quad q_0=\infty.
 \end{cases}
\end{equation}
In each of the above four cases, the exponent $\beta_L$
in \eqref{one} is optimal even for $L=-\Delta_{\mathbb R^n}$
and $\kappa=2$.
\end{enumerate}
\end{theorem}

\begin{remark}\label{rem:power}
\begin{enumerate}
\item[\textup{(i)}]
In the scalar case, Bui and Zheng \cite[Theorem~1.2]{BZ}
obtained a two weight estimate for $L^{-\alpha/\kappa}$
with the weight factor
\[
 K(\mu,\lambda)
 \left([\mu^{-a}]_{A_\infty}^{1/q}
 +[\lambda^b]_{A_\infty}^{1/p'}\right).
\]
When $1<p_0<q_0<\infty$, Theorem~\ref{main}\textup{(i)}
extends this estimate to matrix weights without either
$A_\infty$ condition. To see that neither condition follows
from the finiteness of $K(\mu,\lambda)$, let
\[
 \mu(x)^{-a}=\lambda(x)^b=(1+|x|)^{-n-1}.
\]
Then $K(\mu,\lambda)=1$, whereas
$\mu^{-a}=\lambda^b\notin A_\infty$, since the associated
measure is not doubling. Indeed, for $Q_R=[R,3R]^n$
with $R>1$, we have
\[
 \int_{Q_R}(1+|x|)^{-n-1}\,dx\lesssim R^{-1},
 \qquad
 \int_{2Q_R}(1+|x|)^{-n-1}\,dx\gtrsim1.
\]

\item[\textup{(ii)}]
In the one weight case, since
$
 K(\omega,\omega)
 \leq[\omega]_{A_{1+1/a}}[\omega]_{\mathrm{RH}_b},
$
Theorem~\ref{main}\textup{(ii)} improves the weight factor
\[
 \left([\omega]_{A_{1+1/a}}
 [\omega]_{\mathrm{RH}_b}\right)^{1+\max\{a/q,b/p'\}}
\]
in \cite[Corollary~1.4]{BZ} to $K(\omega,\omega)$
whenever $1<p_0<q_0<\infty$.

\item[\textup{(iii)}]
By \eqref{standard} and \cite[(1.7)]{YYZ}, we have
\[
 [X]_{\mathscr A_{a',b}}=[X^b]_{A_{a',b}}=K(X,X)^b.
\]
When $p_0=1$ and $q_0=\infty$, taking
$L=-\Delta_{\mathbb R^n}$ and $\kappa=2$ in
Theorem~\ref{main}\textup{(ii)}, we recover the sharp
matrix-weighted estimate for $I_\alpha$ established by
Yang, Yuan and Zhang \cite[Theorem~1.1]{YYZ}.
The same estimate holds for integral operators with
$|K_\alpha(x,y)|\lesssim|x-y|^{\alpha-n}$,
as shown in \cite[Corollary~2.16]{YYZ}.

\item[\textup{(iv)}]
When $1<p_0<q_0<\infty$, since $a>p'$ and $b>q$,
it follows from H\"older's inequality that
\[
 [X]_{\mathscr A_{p,q}}^{1/q}
 \leq[X]_{\mathscr A_{a',b}}^{1/b}.
\]
By Remark~\ref{rem:necessity} below,
$\mathscr A_{a',b}\subsetneq\mathscr A_{p,q}$.
Moreover, since
\[
 \frac1{a'}-\frac1b
 =\frac{\alpha}{n}+\frac1{p_0'}+\frac1{q_0}
 >\frac{\alpha}{n},
\]
replacing $(p,q)$ by $(a',b)$ in
\cite[Theorem~1.1]{YYZ} changes the order of the fractional
integral. Theorem~\ref{main}\textup{(ii)} establishes the
sharp exponent $1/b$ of $[X]_{\mathscr A_{a',b}}$ for the
original order $\alpha$ without any pointwise kernel estimate.
\end{enumerate}
\end{remark}

Next we consider fractional convex body sparse forms.
For any cube $Q$, $1\leq u<\infty$ and
$f\in L^u(Q;\mathbb C^d)$, define
\[
 \mathcal C_{u,Q}(f):=
 \left\{\fint_Q f(y)\varphi(y)\,dy:
 \varphi\in L^{u'}(Q;\mathbb C),\
 \langle\varphi\rangle_{u',Q}\leq1\right\}.
\]
For nonempty subsets $A,B\subseteq\mathbb C^d$, write
$|A\cdot B|:=\sup_{z\in A,w\in B}|\langle z,w\rangle|$.
For any subset $\mathcal S$ of a dyadic grid,
$f\in L^{p_0}_{\mathrm{loc}}(\mathbb R^n;\mathbb C^d)$ and
$g\in L^{q_0'}_{\mathrm{loc}}(\mathbb R^n;\mathbb C^d)$, let
\begin{equation}\label{eq1form}
 \Lambda_{\mathcal S}(f,g):=
 \sum_{Q\in\mathcal S}|Q|^{1+\alpha/n}
 \left|\mathcal C_{p_0,Q}(f)\cdot
 \mathcal C_{q_0',Q}(g)\right|.
\end{equation}
Recall that $\mathcal S$ is $\eta$-sparse, with
$\eta\in(0,1)$, if there exist pairwise disjoint measurable
sets $E_Q\subseteq Q$ satisfying $|E_Q|\geq\eta|Q|$
for all $Q\in\mathcal S$.

Following \cite{BZ}, for a scalar linear operator
$T:L_c^{p_0}(\mathbb R^n)\to L^0(\mathbb R^n)$, define
\[
 T^\#_{q_0}h(x):=\sup_{Q\ni x}
 \operatorname{osc}_{q_0}
 \big(T(h\mathbf1_{(3Q)^c});Q\big),
\]
where $L_c^{p_0}(\mathbb R^n)$ consists of compactly
supported $L^{p_0}$ functions and
\[
 \operatorname{osc}_{q_0}(u;Q):=
 \left(\fint_Q\fint_Q
 |u(y)-u(z)|^{q_0}\,dy\,dz\right)^{1/q_0},
\]
with the usual modification when $q_0=\infty$.
An operator $A$ is locally of weak type
$\big(p_0,np_0/(n-\alpha p_0)\big)$ if, for every
$\lambda\in(0,1)$, there exists $\phi_A(\lambda)>0$
such that, for every cube $Q$ and every $h\in L^{p_0}(Q)$,
\begin{equation}\label{locweak}
 \left|\left\{x\in Q:
 |A(h\mathbf1_Q)(x)|
 >\phi_A(\lambda)|Q|^{\alpha/n}
 \langle h\rangle_{p_0,Q}\right\}\right|
 \leq\lambda|Q|.
\end{equation}

Let $M$ denote the uncentered Hardy--Littlewood maximal
operator over cubes and
\[
 [\omega]_{A_\infty}:=
 \sup_Q\frac{\int_Q M(\omega\mathbf1_Q)(x)\,dx}
 {\int_Q\omega(x)\,dx}
\]
be the Fujii--Wilson characteristic of a scalar weight
$\omega$. For matrix weights $U$ and $V$, we consider
the directional $A_\infty$ conditions
\begin{equation}\label{directions}
 \sup_{|e|=1}[|U^{-1}e|^a]_{A_\infty}<\infty
 \quad\text{and}\quad
 \sup_{|e|=1}[|Ve|^b]_{A_\infty}<\infty.
\end{equation}
In the scalar case, these reduce to
$\mu^{-a},\lambda^b\in A_\infty$ for $U=\mu$ and $V=\lambda$.

Our second main result is as follows.

\begin{theorem}\label{abstract}
Let $p_0,p,q,q_0,\alpha,a$ and $b$ be as in \eqref{range}.
Suppose that $U$ and $V$ are two matrix weights satisfying
\eqref{directions} and $K(U,V)<\infty$.
Then the following assertions hold.
\begin{enumerate}
\item[\textup{(i)}]
For any subset $\mathcal S$ of a dyadic grid
$\mathcal D$, any $f\in L^p(U^p)$ and any
$g\in L^{q'}(V^{-q'})$, we have
\begin{align*}
 \Lambda_{\mathcal S}(f,g)
 &\leq C K(U,V)
 \left(
 \sup_{|e|=1}[|U^{-1}e|^a]_{A_\infty}^{1/q}
 +\sup_{|e|=1}[|Ve|^b]_{A_\infty}^{1/p'}
 \right)
 \|f\|_{L^p(U^p)}\|g\|_{L^{q'}(V^{-q'})}.
\end{align*}
In particular, if $X$ is a matrix weight such that
$[X^b]_{A_{a',b}}<\infty$, then, for any $f\in L^p(X^p)$
and any $g\in L^{q'}(X^{-q'})$, we have
\begin{equation}\label{sp}
 \Lambda_{\mathcal S}(f,g)
 \leq C[X^b]_{A_{a',b}}^{\frac1b
 \left(1+\max\left\{\frac aq,\frac b{p'}\right\}\right)}
 \|f\|_{L^p(X^p)}
 \|g\|_{L^{q'}(X^{-q'})}.
\end{equation}
For each fixed $\eta\in(0,1)$, the exponent of
$[X^b]_{A_{a',b}}$ in \eqref{sp} is optimal even when
$\mathcal S$ is restricted to $\eta$-sparse families.

\item[\textup{(ii)}]
Let $T:L_c^{p_0}(\mathbb R^n)\to L^0(\mathbb R^n)$ be a
scalar linear operator such that both $T$ and $T^\#_{q_0}$
satisfy \eqref{locweak}. Then the componentwise action of $T$
on $L^\infty_c(\mathbb R^n;\mathbb C^d)\cap L^p(U^p)$
admits a unique bounded extension from $L^p(U^p)$ to
$L^q(V^q)$, still denoted by $T$. Moreover, for any
$f\in L^p(U^p)$, we have
\begin{equation}\label{eq1weakop}
 \begin{aligned}
 \|Tf\|_{L^q(V^q)}
 &\leq C K(U,V)
 \left(
 \sup_{|e|=1}[|U^{-1}e|^a]_{A_\infty}^{1/q}
 +\sup_{|e|=1}[|Ve|^b]_{A_\infty}^{1/p'}
 \right)\|f\|_{L^p(U^p)}.
 \end{aligned}
\end{equation}
In the case $U=V=X$, the optimal exponent of
$[X^b]_{A_{a',b}}$ for this class of operators is
\[
 \frac1b\left(1+\max\left\{\frac aq,\frac b{p'}\right\}\right).
\]
\end{enumerate}
\end{theorem}

\begin{remark}\label{rem:sparse}
\begin{enumerate}
\item[\textup{(i)}]
When $d=1$, by scalar duality, we have
\[
 |\mathcal C_{p_0,Q}(f)\cdot\mathcal C_{q_0',Q}(g)|
 =\langle f\rangle_{p_0,Q}\langle g\rangle_{q_0',Q}.
\]
Thus, Theorem~\ref{abstract}\textup{(i)} extends
\cite[Theorem~3.2]{BZ} to matrix weights and arbitrary
subfamilies of a dyadic grid.
When $p_0=1$, $q_0=\infty$ and $U=V=X$, by
\eqref{eq2c:body} and \eqref{P}, \eqref{sp} also follows
from \cite[Theorem~2.8]{YYZ} for any subfamily of a dyadic grid of the form given in \cite[(2.8)]{YYZ}.
For general $p_0$ and $q_0$, we apply the chain decomposition
in \cite[Theorem~2.9]{YYZ} to estimate the mixed
$L_x^{q_0'}(L_y^{p_0})$ averages in \eqref{P}, increasing
the exponents $a$ and $b$ separately as in \eqref{posthm}.

\item[\textup{(ii)}]
In Section~\ref{s2}, we construct a  linear operator
satisfying the assumptions of \cite[Theorem~1.7]{BZ}
with $m=0$ for which the exponent in
Theorem~\ref{abstract}\textup{(ii)} is sharp.

\item[\textup{(iii)}]
When $1<p_0<q_0<\infty$, the optimal exponent of
$[X^b]_{A_{a',b}}$ in \eqref{sp} is larger than that in
\eqref{one} by
\[
 \max\left\{\frac{a}{bq},\frac1{p'}\right\}>0.
\]
The improvement in \eqref{one} follows from the additional
decay in \eqref{local} when either function is restricted
to a subcube of $Q$. Moreover, as shown in
Remark~\ref{rem:necessity}, $L^{-\alpha/\kappa}$ may be
bounded from $L^p(X^p)$ to $L^q(X^q)$ even when
$\Lambda_{\mathcal S}$ is unbounded on
$L^p(X^p)\times L^{q'}(X^{-q'})$ for a family
$\mathcal S$ consisting of a single cube.
\end{enumerate}
\end{remark}

Next we consider iterated commutators of $L^{-\alpha/\kappa}$.
Following Bloom's work \cite{Bloom} on the Hilbert transform,
Holmes, Rahm and Spencer \cite{HRS} and Accomazzo,
Mart\'inez-Perales and Rivera-R\'ios \cite{AMR} characterized
the  two weight  boundedness of the first and higher order
commutators of $I_\alpha$, respectively. For the corresponding
estimates for sparse forms, see \cite{LLO}.
In the matrix-weighted setting, commutators with matrix-valued
symbols were studied in \cite{IPT} for Calder\'on--Zygmund
operators and in \cite{CI} for fractional integrals.
Here we establish sharp matrix-weighted estimates for
iterated commutators of $L^{-\alpha/\kappa}$ with scalar
symbols when $1<p_0<p<q<q_0<\infty$.

Let $m\in\mathbb N$ and let
$c\in L^1_{\mathrm{loc}}(\mathbb R^n)$ be real-valued.
Denote by $\mathcal T_c$ the space of bounded compactly
supported functions $h$ such that $c$ is essentially bounded
on $\{h\neq0\}$. For $f,g\in\mathcal T_c$, define
\begin{equation}\label{eq1ad}
 \left\langle(L^{-\alpha/\kappa})_c^m f,g\right\rangle
 :=\sum_{j=0}^m(-1)^j\binom mj
 \left\langle L^{-\alpha/\kappa}(c^jf),c^{m-j}g\right\rangle.
\end{equation}
By the definition of $\mathcal T_c$, each term in
\eqref{eq1ad} is well defined. We set
$(L^{-\alpha/\kappa})_c^0:=L^{-\alpha/\kappa}$.

For matrix weights $U$ and $V$ with $U^b,V^b\in A_{a',b}$,
let
\begin{equation}\label{eq1nu}
 \nu(x):=\|V(x)U(x)^{-1}\|^{-1/m}
 \quad\text{for almost every }x\in\mathbb R^n.
\end{equation}
Since $\nu^m\leq\|U\|\,\|V^{-1}\|$ and
$\|U\|^b,\|V^{-1}\|^a\in L^1_{\mathrm{loc}}(\mathbb R^n)$,
it follows from \eqref{eq1rel} and H\"older's inequality
that $\nu\in L^1_{\mathrm{loc}}(\mathbb R^n)$.
In the scalar case, \eqref{eq1nu} reduces to the Bloom
weight $\nu=(\mu/\lambda)^{1/m}$ in \cite[(4.1)]{BZ}.

Recall that $c\in\mathrm{BMO}_\nu(\mathbb R^n)$ if
\[
 \|c\|_{\mathrm{BMO}_\nu}
 :=\sup_Q\frac1{\nu(Q)}\int_Q|c(x)-c_Q|\,dx<\infty,
\]
where $\nu(Q):=\int_Q\nu(x)\,dx$ and
$c_Q:=\fint_Q c(x)\,dx$.
When $U=V$, we have $\nu=1$ almost everywhere and hence
$\mathrm{BMO}_\nu(\mathbb R^n)=\mathrm{BMO}(\mathbb R^n)$.

Our third main result is as follows.

\begin{theorem}\label{comthm}
Suppose that $L$ satisfies \textup{(A1)} and \textup{(A2)}
with $1<p_0<p<q<q_0<\infty$.
Let $m\in\mathbb N$ and $\alpha$, $a$ and $b$ be as
in \eqref{range}. Then the following assertions hold.
\begin{enumerate}
\item[\textup{(i)}]
Let $U$ and $V$ be two matrix weights such that
$[U^b]_{A_{a',b}}<\infty$ and $[V^b]_{A_{a',b}}<\infty$,
and  $\nu$ be as in \eqref{eq1nu}.
If $c\in\mathrm{BMO}_\nu(\mathbb R^n)$, then, for any
$f\in L^p(U^p)$, we have
\begin{equation}\label{bloom}
 \begin{aligned}
 \|(L^{-\alpha/\kappa})_c^m f\|_{L^q(V^q)}\leq C\|c\|_{\mathrm{BMO}_\nu}^m
 \|f\|_{L^p(U^p)}
 \begin{cases}
 K(U,U)^{ma}K(V,V),&1<p_0\leq2,\\[3pt]
 K(U,U)K(V,V),&p_0>2.
 \end{cases}
 \end{aligned}
\end{equation}
Over the class of operators satisfying \textup{(A1)} and
\textup{(A2)} for some $\epsilon>0$, the exponent of either
$K(U,U)$ or $K(V,V)$ in \eqref{bloom} is optimal when the
other exponent is fixed.

\item[\textup{(ii)}]
Let $X$ be a matrix weight such that
$[X^b]_{A_{a',b}}<\infty$.
If $c\in\mathrm{BMO}(\mathbb R^n)$, then for any
$f\in L^p(X^p)$, we have
\begin{equation}\label{comsharp}
 \begin{aligned}
 \|(L^{-\alpha/\kappa})_c^m f\|_{L^q(X^q)}\leq C\|c\|_{\mathrm{BMO}}^m
 \|f\|_{L^p(X^p)}
 \begin{cases}
 [X^b]_{A_{a',b}}^{(1+ma)/b},&1<p_0\leq2,\\[4pt]
 [X^b]_{A_{a',b}}^{1/b},&p_0>2.
 \end{cases}
 \end{aligned}
\end{equation}
In both cases, the exponent of $[X^b]_{A_{a',b}}$
in \eqref{comsharp} is optimal over the same class of
operators as in \textup{(i)}.

\item[\textup{(iii)}]
Suppose that the adjoint semigroup
$\{e^{-tL^*}\}_{t>0}$ satisfies \eqref{ann} with $k=0$
and $(u,v)=(q_0',p_0')$.
Then, under the same assumptions on the weights
and the symbol in \textup{(i)} and \textup{(ii)}, the
estimates \eqref{bloom} and \eqref{comsharp} hold for the $1<p_0<p<q<q_0<\infty$ with the
weight factors
\[
 K(U,U)K(V,V)
 \quad\text{and}\quad
 [X^b]_{A_{a',b}}^{1/b}.
\]
Moreover, these exponents are optimal.
\end{enumerate}
\end{theorem}

\begin{remark}\label{re1}
\begin{enumerate}
\item[\textup{(i)}]
Since $K(\omega,\omega)^b=[\omega^b]_{A_{1+b/a}}$
for any scalar weight $\omega$, the weight conditions
in Theorem~\ref{comthm}\textup{(i)} reduce in the scalar
case to
\[
 \mu^b,\lambda^b\in A_{1+b/a}(\mathbb R^n),
 \qquad \nu=(\mu/\lambda)^{1/m},
\]
as in \cite[Theorem~4.1]{BZ}.

\item[\textup{(ii)}]
In the one weight case, the exponent of
$[\omega]_{A_{1+1/a}}[\omega]_{\mathrm{RH}_b}$
in \cite[Theorem~1.5]{BZ} is
\[
 1+\max\left\{\frac aq,\frac b{p'}\right\}
 +m\max\{p_0p,p_0a,q_0'q',q_0'b\}>1+ma.
\]
Since $K(\omega,\omega)\leq
[\omega]_{A_{1+1/a}}[\omega]_{\mathrm{RH}_b}$,
Theorem~\ref{comthm}\textup{(ii)} improves this estimate
even in the scalar case. The optimal exponent of
$K(\omega,\omega)$ is $1+ma$ for $1<p_0\leq2$
and $1$ for $p_0>2$.

\item[\textup{(iii)}]
Under the additional assumption in
Theorem~\ref{comthm}\textup{(iii)}, the optimal exponent
of $[X^b]_{A_{a',b}}$ remains $1/b$ for every
$m\in\mathbb N$, as in Theorem~\ref{main}\textup{(ii)}.
In particular, since the heat semigroup is self-adjoint
and satisfies Gaussian kernel bounds, this exponent is
sharp for $(I_\alpha)_c^m$ uniformly over all real-valued
symbols $c$ with $\|c\|_{\mathrm{BMO}}\leq1$ whenever
$1<p_0<p<q<q_0<\infty$.

\item[\textup{(iv)}]
The sharpness in Theorem~\ref{comthm}\textup{(i)}
and \textup{(ii)} is understood over the class of
operators satisfying \textup{(A1)} and \textup{(A2)}
for some $\epsilon>0$. For $1<p_0\leq2$, the example
in Section~\ref{s4} proves the sharpness of
\eqref{comsharp} for every
$0<\epsilon<\min\{\kappa,n/p_0'\}$.

\item[\textup{(v)}]
When $p_0>2$, taking $U=V=X$ in \eqref{bloom} yields
only the weight factor $[X^b]_{A_{a',b}}^{2/b}$.
To obtain the sharp exponent $1/b$, we lower both
$a$ and $b$ in \eqref{joint} and apply H\"older's
inequality and the John--Nirenberg inequality to the
mixed averages in \eqref{eq4bjoint}.
\end{enumerate}
\end{remark}

The remainder of this paper is organized as follows.
In Section~\ref{s2}, we establish a quantitative estimate for
sums of mixed averages over a dyadic grid and apply it to
prove Theorem~\ref{abstract}. In particular, we construct a
   linear operator satisfying \eqref{locweak} together
with its sharp grand maximal truncation to prove the optimality
of the exponent in Theorem~\ref{abstract}\textup{(ii)}.
In Section~\ref{s3}, we establish local estimates for
$e^{-tL}$ and $e^{-tL^*}$, which, combined with the estimates
obtained in Section~\ref{s2}, enable us to prove
Theorem~\ref{main}. Section~\ref{s4} is devoted to the proof
of Theorem~\ref{comthm}. In particular, for $1<p_0\leq2$,
we construct a nonsymmetric operator associated with the
dyadic Haar system to establish the optimality of the
exponent $(1+ma)/b$ in \eqref{comsharp}.

\section{Proof of Theorem~\ref{abstract}}\label{s2}
\hskip\parindent
In this section, we first establish an estimate for sums of mixed averages over a
dyadic grid. A key feature of \eqref{posthm} below is that only
the exponent $a$ is increased in the first term on the right-hand
side, and only the exponent $b$ in the second. We thus estimate the dependence on the two directional
$A_\infty$ characteristics separately.


For a nonnegative measurable function $H$ on
$\mathbb R^n\times\mathbb R^n$, a cube $Q\subset\mathbb R^n$
and $1\leq A,B<\infty$, define
\[
 [H]_{A,B;Q}:=\left\{\fint_Q\left[\fint_Q H(x,y)^A\,dy\right]^{B/A}dx\right\}^{1/B},
 \qquad [H]_{A,B}:=\sup_Q[H]_{A,B;Q}.
\]
For measurable functions $F$ and $G$ on $\mathbb R^n$, let
\begin{equation}\label{P}
 P_Q(F,G):=|Q|^{1+\alpha/n}
 \left\{\fint_Q\left[\fint_Q H(x,y)^{p_0}|F(y)|^{p_0}\,dy\right]^{q_0'/p_0}|G(x)|^{q_0'}\,dx\right\}^{1/q_0'}.
\end{equation}
For $a\leq A<\infty$ and $b\leq B<\infty$, let
\[
 \frac1i=\frac1{p_0}-\frac1A,\qquad
 \frac1j=\frac1{q_0'}-\frac1B.
\]
Applying H\"older's inequality first in $y$ and then in $x$
and using $1/p+1/q'=1+\alpha/n$, we obtain
\begin{equation}\label{holder}
 P_Q(F,G)\leq[H]_{A,B;Q}\,|Q|^{1/p}\langle F\rangle_{i,Q}\,|Q|^{1/q'}\langle G\rangle_{j,Q}.
\end{equation}
In particular, taking $(A,B)=(a,b)$ yields
\[
 P_Q(F,G)\leq[H]_{a,b;Q}\|F\|_{L^p(Q)}\|G\|_{L^{q'}(Q)}.
\]

Let us recall the chain decomposition of Yang, Yuan and Zhang
\cite[Section~2.2, (2.10) and (2.11)]{YYZ} for finite families.
Let $\mathcal F$ be a finite  subfamily  of a dyadic grid
$\mathcal D$. Suppose that
$\|F\|_{L^p(\mathbb R^n)}=\|G\|_{L^{q'}(\mathbb R^n)}=1$
and define the probability measure
\[
 \omega(E):=\frac12\int_E\left(|F(x)|^p+|G(x)|^{q'}\right)\,dx.
\]
For each $Q\in\mathcal F$, consider the maximal cubes
$P\in\mathcal F$ strictly contained in $Q$.
By disjointness, at most one such cube satisfies
$\omega(P)>\omega(Q)/2$. If it exists, we take it as
the immediate successor of $Q$ in the same chain.
All remaining maximal proper subcubes and all maximal
cubes of $\mathcal F$ are roots of chains.

Let $\mathcal R_0$ consist of the maximal cubes of $\mathcal F$.
For $l\geq0$, let $\mathcal R_{l+1}$ consist of the initial
cubes of the new chains arising from those starting in
$\mathcal R_l$. By construction, the cubes in each
$\mathcal R_l$ are pairwise disjoint and
\[
 \omega(R)\leq2^{-l}\quad(R\in\mathcal R_l),
 \qquad \sum_{R\in\mathcal R_l}\omega(R)\leq1.
\]
Hence, since $1/p+1/q'=1+\alpha/n$ and $\alpha>0$,
\begin{equation}\label{tops}
 \sum_{l\geq0}\sum_{R\in\mathcal R_l}\|F\|_{L^p(R)}\|G\|_{L^{q'}(R)}
 \leq2^{1+\alpha/n}\sum_{l\geq0}\sum_{R\in\mathcal R_l}\omega(R)^{1+\alpha/n}
 \leq2^{1+\alpha/n}\sum_{l\geq0}2^{-l\alpha/n}\lesssim1.
\end{equation}

\begin{lemma}\label{chain}
Let $Q_0\supsetneq\cdots\supsetneq Q_N$ be cubes in a
dyadic grid. For $1\leq i<p$, $1\leq j<q'$,
$F\in L^p(Q_0)$ and $G\in L^{q'}(Q_0)$, we have
\begin{align*}
 \left\{\sum_{k=0}^N\left[|Q_k|^{1/p}\langle F\rangle_{i,Q_k}\right]^q\right\}^{1/q}
 &\lesssim\left(\frac1i-\frac1p\right)^{-1/q}\|F\|_{L^p(Q_0)},\\
 \left\{\sum_{k=0}^N\left[|Q_k|^{1/q'}\langle G\rangle_{j,Q_k}\right]^{p'}\right\}^{1/p'}
 &\lesssim\left(\frac1j-\frac1{q'}\right)^{-1/p'}\|G\|_{L^{q'}(Q_0)}.
\end{align*}
\end{lemma}

\begin{proof}
Set $Q_{N+1}:=\varnothing$ and $E_k:=Q_k\setminus Q_{k+1}$
for $0\leq k\leq N$. Then the sets $E_k$ are pairwise
disjoint and $|E_k|\geq|Q_k|/2$. By H\"older's inequality, we obtain
\[
 |Q_k|^{1/p}\langle F\rangle_{i,Q_k}
 \leq\|F\|_{L^p(Q_k)}\leq\|F\|_{L^p(Q_0)}.
\]
Since $q>p$ and $\|M\|_{L^t\to L^t}\lesssim t'$ for
$1<t<\infty$, we obtain
\begin{align*}
 \sum_{k=0}^N\left[|Q_k|^{1/p}\langle F\rangle_{i,Q_k}\right]^q
 &\leq\|F\|_{L^p(Q_0)}^{q-p}\sum_{k=0}^N|Q_k|\langle F\rangle_{i,Q_k}^p\\
 &\leq2\|F\|_{L^p(Q_0)}^{q-p}\int_{Q_0}
 \left[M(|F|^i\mathbf1_{Q_0})(x)\right]^{p/i}\,dx\\
 &\lesssim\left(\frac p{p-i}\right)^{p/i}\|F\|_{L^p(Q_0)}^q.
\end{align*}
Moreover, by $(1+t)^{1/t}\leq e$ for $t>0$,
\[
 \left(\frac p{p-i}\right)^{p/i}
 =\frac p{p-i}\left(1+\frac i{p-i}\right)^{(p-i)/i}
 \leq\frac{ep}{p-i}\leq e\left(\frac1i-\frac1p\right)^{-1}.
\]
Taking the $q$-th root proves the first inequality.
Since $q'<p'$, the second follows by replacing
$(p,q,i,F)$ with $(q',p',j,G)$.
\end{proof}

\begin{proposition}\label{pos}
Let $a<A<\infty$ and $b<B<\infty$.
For any dyadic grid $\mathcal D$,
$F\in L^p(\mathbb R^n)$ and $G\in L^{q'}(\mathbb R^n)$,
we have
\begin{equation}\label{posthm}
 \sum_{Q\in\mathcal D}P_Q(F,G)
 \lesssim\left[\left(\frac1a-\frac1A\right)^{-1/q}[H]_{A,b}
 +\left(\frac1b-\frac1B\right)^{-1/p'}[H]_{a,B}\right]
 \|F\|_{L^p(\mathbb R^n)}\|G\|_{L^{q'}(\mathbb R^n)}.
\end{equation}
\end{proposition}

\begin{proof}
We may assume that $[H]_{A,b}+[H]_{a,B}<\infty$ and,
by homogeneity, that
$\|F\|_{L^p(\mathbb R^n)}=\|G\|_{L^{q'}(\mathbb R^n)}=1$.
By \eqref{holder}, we know that $P_Q(F,G)<\infty$ for every cube $Q$.

Let $\mathcal F$ be a finite  subfamily  of $\mathcal D$
and decompose $\mathcal F$ into chains as above.
Fix a chain $Q_0\supsetneq\cdots\supsetneq Q_N$ and
let $E_k$ be as in the proof of Lemma~\ref{chain}.
For $0\leq k<N$, since
$1/p_0+1/q_0'-1-\alpha/n=1/a+1/b$, by \eqref{P}, we have
\[
 P_{Q_k}(F\mathbf1_{Q_{k+1}},G\mathbf1_{Q_{k+1}})
 =\left(\frac{|Q_{k+1}|}{|Q_k|}\right)^{1/a+1/b}P_{Q_{k+1}}(F,G)
 \leq2^{-n(1/a+1/b)}P_{Q_{k+1}}(F,G).
\]
By monotonicity and the triangle inequality for the mixed norm, we have
\[
 P_{Q_k}(F,G)\leq P_{Q_k}(F,G\mathbf1_{E_k})
 +P_{Q_k}(F\mathbf1_{E_k},G)+2^{-n(1/a+1/b)}P_{Q_{k+1}}(F,G).
\]
Summing over $0\leq k<N$ and using $E_N=Q_N$, we obtain
\begin{equation}\label{eq2c:shell}
 \left[1-2^{-n(1/a+1/b)}\right]\sum_{k=0}^N P_{Q_k}(F,G)
 \leq\sum_{k=0}^N P_{Q_k}(F,G\mathbf1_{E_k})
 +\sum_{k=0}^N P_{Q_k}(F\mathbf1_{E_k},G).
\end{equation}

Let
\[
 \frac1i=\frac1{p_0}-\frac1A=\frac1p+\frac1a-\frac1A,
 \qquad
 \frac1j=\frac1{q_0'}-\frac1B=\frac1{q'}+\frac1b-\frac1B.
\]
Then $1\leq i<p$ and $1\leq j<q'$.
By \eqref{holder} with $(A,b)$, H\"older's inequality
with exponents $q,q'$ and Lemma~\ref{chain}, we obtain
\begin{align*}
 \sum_{k=0}^N P_{Q_k}(F,G\mathbf1_{E_k})
 &\leq[H]_{A,b}\sum_{k=0}^N|Q_k|^{1/p}\langle F\rangle_{i,Q_k}\|G\|_{L^{q'}(E_k)}\\
 &\leq[H]_{A,b}\left\{\sum_{k=0}^N
 \left[|Q_k|^{1/p}\langle F\rangle_{i,Q_k}\right]^q
 \right\}^{1/q}\|G\|_{L^{q'}(Q_0)}\\
 &\lesssim[H]_{A,b}\left(\frac1a-\frac1A\right)^{-1/q}
 \|F\|_{L^p(Q_0)}\|G\|_{L^{q'}(Q_0)}.
\end{align*}
Similarly, by \eqref{holder} with $(a,B)$, H\"older's
inequality with exponents $p,p'$ and Lemma~\ref{chain},
we find that
\begin{align*}
 \sum_{k=0}^N P_{Q_k}(F\mathbf1_{E_k},G)
 &\leq[H]_{a,B}\sum_{k=0}^N\|F\|_{L^p(E_k)}|Q_k|^{1/q'}\langle G\rangle_{j,Q_k}\\
 &\leq[H]_{a,B}\|F\|_{L^p(Q_0)}
 \left\{\sum_{k=0}^N\left[|Q_k|^{1/q'}\langle G\rangle_{j,Q_k}\right]^{p'}
 \right\}^{1/p'}\\
 &\lesssim[H]_{a,B}\left(\frac1b-\frac1B\right)^{-1/p'}
 \|F\|_{L^p(Q_0)}\|G\|_{L^{q'}(Q_0)}.
\end{align*}
Since $1/a+1/b>0$, combining these estimates with
\eqref{eq2c:shell}, we deduce
\eqref{posthm} for $\mathcal F$ from \eqref{tops} and
homogeneity. Letting $\mathcal F$ increase to $\mathcal D$,
we obtain \eqref{posthm} by monotone convergence.
\end{proof}


\begin{proof}[Proof of Theorem~\ref{abstract}]
We first prove the upper bounds in \textup{(i)}.
Let $H(x,y):=\|V(x)U(y)^{-1}\|$ and assume that
$[H]_{a,b}=K(U,V)<\infty$.
By the definition of the operator norm, we have
\[
 \max\left\{\frac{\|U(y)^{-1}\|}{\|V(x)^{-1}\|},\frac{\|V(x)\|}{\|U(y)\|}\right\}\leq H(x,y).
\]
Since the mixed average of each quotient over $Q\times Q$ is a
product of two strictly positive factors, it follows that
$\|U^{-1}\|^a,\|V\|^b\in L^1_{\mathrm{loc}}(\mathbb R^n)$.
For $f\in L^p(U^p)$ and $g\in L^{q'}(V^{-q'})$, by \eqref{range}
and H\"older's inequality, we obtain
\[
 \langle f\rangle_{p_0,Q}\leq\big\langle\|U^{-1}\|\big\rangle_{a,Q}\langle Uf\rangle_{p,Q},\qquad \langle g\rangle_{q_0',Q}\leq\big\langle\|V\|\big\rangle_{b,Q}\langle V^{-1}g\rangle_{q',Q}.
\]
Since $V(x)$ is Hermitian, it follows that
\[
 |\langle f(y),g(x)\rangle|\leq H(x,y)|U(y)f(y)|\,|V(x)^{-1}g(x)|.
\]
For $\langle\varphi\rangle_{p_0',Q}\leq1$ and
$\langle\psi\rangle_{q_0,Q}\leq1$, by H\"older's inequality
first in $y$ and then in $x$, we find that
\[
 \left|\left\langle\fint_Q f(y)\varphi(y)\,dy,\fint_Q g(x)\psi(x)\,dx\right\rangle\right|\leq |Q|^{-1-\alpha/n}P_Q(|Uf|,|V^{-1}g|).
\]
Taking the supremum over all such $\varphi$ and $\psi$, we obtain
\begin{equation}\label{eq2c:body}
 |Q|^{1+\alpha/n}|\mathcal C_{p_0,Q}(f)\cdot\mathcal C_{q_0',Q}(g)|\leq P_Q(|Uf|,|V^{-1}g|).
\end{equation}

Fix a cube $Q$. Choose a basis $\{v_i\}_{i=1}^d$ of maximal
absolute determinant in the unit ball of the norm
$z\mapsto\langle Vz\rangle_{b,Q}$, and let $\{v_i^*\}_{i=1}^d$
be its dual basis. By replacing the $i$-th column by
$z/\langle Vz\rangle_{b,Q}$ for $z\neq0$, we have
\[
 |\langle z,v_i^*\rangle|\leq\langle Vz\rangle_{b,Q}.
\]
For $h\in L^{a'}(Q;\mathbb C^d)$ with
$\langle h\rangle_{a',Q}\leq1$, let
$z:=\fint_Q U(y)^{-1}h(y)\,dy$.
By H\"older's inequality, we obtain
\[
 |V(x)z|\leq\fint_Q H(x,y)|h(y)|\,dy\leq\left(\fint_Q H(x,y)^a\,dy\right)^{1/a}.
\]
Hence
\[
 \left|\fint_Q\langle h(y),U(y)^{-1}v_i^*\rangle\,dy\right|=|\langle z,v_i^*\rangle|\leq\langle Vz\rangle_{b,Q}\leq[H]_{a,b;Q}.
\]
By duality, we conclude that
\begin{equation}\label{eq2c:basis}
 \langle Vv_i\rangle_{b,Q}\leq1,\qquad \langle U^{-1}v_i^*\rangle_{a,Q}\leq[H]_{a,b;Q}\leq K(U,V),\qquad 1\leq i\leq d.
\end{equation}

For $c_n>0$ sufficiently small, set
\[
 A:=a\left(1+\frac{c_n}{\sup_{|e|=1}[|U^{-1}e|^a]_{A_\infty}}\right),\qquad B:=b\left(1+\frac{c_n}{\sup_{|e|=1}[|Ve|^b]_{A_\infty}}\right).
\]
By the reverse H\"older inequality in \cite[Theorem~2.3]{HPR},
we have, uniformly in $e\in\mathbb C^d$,
\[
 \langle U^{-1}e\rangle_{A,Q}\lesssim\langle U^{-1}e\rangle_{a,Q},\qquad \langle Ve\rangle_{B,Q}\lesssim\langle Ve\rangle_{b,Q}.
\]
Expanding $U(y)^{-1}z$ in the basis $\{v_i\}_{i=1}^d$ and
taking the supremum over $|z|=1$, we find that
\[
 H(x,y)\leq\sum_{i=1}^d|V(x)v_i|\,|U(y)^{-1}v_i^*|.
\]
From Minkowski's inequality, the above reverse H\"older
estimates and \eqref{eq2c:basis}, we deduce that
\[
 [H]_{A,B;Q}\leq\sum_{i=1}^d\langle Vv_i\rangle_{B,Q}\langle U^{-1}v_i^*\rangle_{A,Q}\lesssim\sum_{i=1}^d\langle Vv_i\rangle_{b,Q}\langle U^{-1}v_i^*\rangle_{a,Q}\lesssim[H]_{a,b;Q}.
\]
In particular,
\begin{equation}\label{bump}
 [H]_{A,b}\lesssim K(U,V),\qquad [H]_{a,B}\lesssim K(U,V).
\end{equation}

Now we assume  that both conditions in \eqref{directions} hold.
Since both suprema are at least one, it follows that
\[
 \frac1a-\frac1A\sim\left(\sup_{|e|=1}[|U^{-1}e|^a]_{A_\infty}\right)^{-1},\qquad \frac1b-\frac1B\sim\left(\sup_{|e|=1}[|Ve|^b]_{A_\infty}\right)^{-1}.
\]
From Proposition~\ref{pos}, \eqref{eq2c:body} and \eqref{bump},
we conclude that, for every  subfamily  $\mathcal S$ of
a dyadic grid,
\begin{equation}\label{mixedmax}
 \Lambda_{\mathcal S}(f,g)\lesssim K(U,V)\left(\sup_{|e|=1}[|U^{-1}e|^a]_{A_\infty}^{1/q}+\sup_{|e|=1}[|Ve|^b]_{A_\infty}^{1/p'}\right)\|f\|_{L^p(U^p)}\|g\|_{L^{q'}(V^{-q'})}.
\end{equation}

Suppose now that $U=V=X$. Since $X$ is Hermitian, for any
$e\in\mathbb C^d\setminus\{0\}$, we have
\[
 \max\left\{\frac{|X(x)e|}{|X(y)e|},\frac{|X(y)^{-1}e|}{|X(x)^{-1}e|}\right\}\leq\|X(x)X(y)^{-1}\|=\|X(y)^{-1}X(x)\|.
\]
Taking mixed averages over $Q\times Q$ and then the supremum
over all cubes $Q$, we obtain
\begin{equation}\label{dir}
 [|X^{-1}e|^a]_{A_{1+a/b}}\leq K(X,X)^a,\qquad [|Xe|^b]_{A_{1+b/a}}\leq K(X,X)^b.
\end{equation}
Since $K(X,X)\geq1$ and
$[w]_{A_\infty}\lesssim_t[w]_{A_t}$ for $1<t<\infty$,
it follows from \eqref{mixedmax} and \eqref{dir} that
\[
 \Lambda_{\mathcal S}(f,g)\lesssim K(X,X)^{1+\max\{a/q,b/p'\}}\|f\|_{L^p(X^p)}\|g\|_{L^{q'}(X^{-q'})}.
\]
By \eqref{standard}, we obtain \eqref{sp}.
This proves the upper bounds in \textup{(i)}.

Next we prove the upper bounds in \textup{(ii)}.
Let $T$ be as in Theorem~\ref{abstract}\textup{(ii)}.
For $f,g\in L^\infty_c(\mathbb R^n;\mathbb C^d)$, fix a cube
$Q_0$ containing both supports. We claim that there exists
a $1/2$-sparse family $\mathcal S$ of dyadic subcubes of
$Q_0$ such that
\begin{equation}\label{eq2c:weak}
 \int_{\mathbb R^n}|\langle Tf(x),g(x)\rangle|\,dx\lesssim\sum_{Q\in\mathcal S}|Q|^{1+\alpha/n}|\mathcal C_{p_0,3Q}(f)\cdot\mathcal C_{q_0',3Q}(g)|.
\end{equation}

For $1\leq u<\infty$, $h\in L^u(3Q;\mathbb C^d)$ and
$v\in\mathbb C^d$, by scalar duality, we have
\[
 \sup_{z\in\mathcal C_{u,3Q}(h)}|\langle z,v\rangle|=\big\langle\langle h,v\rangle\big\rangle_{u,3Q}.
\]
At each stage of the construction, let
$S_Q:=\operatorname{span}\mathcal C_{p_0,3Q}(f)$ and
$l:=\dim S_Q$. Taking $v$ in an orthonormal basis of
$S_Q^\perp$, we deduce that $f(x)\in S_Q$ for almost every
$x\in3Q$. If $l=0$, set $\mathcal P_Q=\varnothing$,
$E_Q=Q$ and $W_Q=0$, and stop the construction on $Q$.

For $l\geq1$, the compactness of $\mathcal C_{p_0,3Q}(f)$
follows from the weak compactness of the scalar test ball if
$p_0>1$ and its weak-$*$ compactness if $p_0=1$.
Choose $v_1,\ldots,v_l\in\mathcal C_{p_0,3Q}(f)$ of maximal
absolute determinant in orthonormal coordinates on $S_Q$.
Let $\{v_i^*\}_{i=1}^l$ be the corresponding dual basis and
set $h_i:=\langle f\mathbf1_{3Q},v_i^*\rangle$.
By column replacement and scalar duality, we obtain
\[
 f\mathbf1_{3Q}=\sum_{i=1}^l h_iv_i,\qquad \langle h_i\rangle_{p_0,3Q}\leq1,\qquad \big\langle\langle g,v_i\rangle\big\rangle_{q_0',3Q}\leq|\mathcal C_{p_0,3Q}(f)\cdot\mathcal C_{q_0',3Q}(g)|.
\]

Set
\[
 \Omega_Q:=\bigcup_{i=1}^l\left\{x\in Q:|Th_i(x)|+T^\#_{q_0}h_i(x)>C_0|Q|^{\alpha/n}\ \text{or}\ M_{p_0}h_i(x)>C_0\right\}.
\]
Let $\lambda:=2^{-n-5}/(3^nd)$ and choose
$C_0\geq3^\alpha[\phi_T(\lambda)+\phi_{T^\#_{q_0}}(\lambda)]$
sufficiently large. By \eqref{locweak} on $3Q$ and the weak
type $(p_0,p_0)$ estimate for $M_{p_0}$, we have
\[
 |\Omega_Q|\leq3^nd\left(2\lambda+C_nC_0^{-p_0}\right)|Q|\leq2^{-n-3}|Q|.
\]
Let $\mathcal P_Q$ consist of all maximal dyadic subcubes $P$
of $Q$ satisfying $|P\cap\Omega_Q|>2^{-n-2}|P|$, and set
$E_Q:=Q\setminus\bigcup_{P\in\mathcal P_Q}P$.
By the dyadic differentiation theorem and maximality, we find that
\[
 |E_Q\cap\Omega_Q|=0,\qquad \sum_{P\in\mathcal P_Q}|P|\leq2^{n+2}|\Omega_Q|\leq\tfrac12|Q|,\qquad |P\cap\Omega_Q|\leq\tfrac14|P|\quad(P\in\mathcal P_Q).
\]

Fix $P\in\mathcal P_Q$ and let
$u_{i,P}:=T(h_i\mathbf1_{(3P)^c})$.
Since $|P\setminus\Omega_Q|>0$, it follows from the definitions
of $M_{p_0}$ and $T^\#_{q_0}$ that
\[
 \langle h_i\rangle_{p_0,3P}\leq C_0,\qquad \operatorname{osc}_{q_0}(u_{i,P};P)\leq C_0|Q|^{\alpha/n}.
\]
By \eqref{locweak} for $T$ on $3P$ with parameter
$1/(4\cdot3^n)$, for each $i$ we obtain a measurable set
$F_{i,P}\subseteq P\setminus\Omega_Q$ with
$|F_{i,P}|\geq|P|/2$ such that
\[
 |u_{i,P}(y)|\leq|Th_i(y)|+|T(h_i\mathbf1_{3P})(y)|\lesssim|Q|^{\alpha/n}\quad\text{for a.e. }y\in F_{i,P}.
\]
By the triangle inequality in $L^{q_0}(P\times F_{i,P})$
with normalized measure, we obtain
\[
 \langle u_{i,P}\rangle_{q_0,P}\leq2^{1/q_0}\operatorname{osc}_{q_0}(u_{i,P};P)+\langle u_{i,P}\rangle_{\infty,F_{i,P}}\lesssim|Q|^{\alpha/n}.
\]
This estimate also holds for $q_0=\infty$.

Let
\[
 W_Q:=\mathbf1_Q T(f\mathbf1_{3Q})-\sum_{P\in\mathcal P_Q}\mathbf1_P T(f\mathbf1_{3P}).
\]
Since $3P\subseteq3Q$ and the cubes in $\mathcal P_Q$ are
pairwise disjoint, it follows that
\[
 W_Q=\sum_{i=1}^l\left(\mathbf1_{E_Q}Th_i+\sum_{P\in\mathcal P_Q}\mathbf1_Pu_{i,P}\right)v_i,\qquad \big\langle\langle W_Q,v_i^*\rangle\big\rangle_{q_0,Q}\lesssim|Q|^{\alpha/n}.
\]
By H\"older's inequality, we have
\[
 \int_Q|\langle W_Q(x),g(x)\rangle|\,dx\lesssim|Q|^{1+\alpha/n}\sum_{i=1}^l\big\langle\langle g,v_i\rangle\big\rangle_{q_0',3Q}\lesssim|Q|^{1+\alpha/n}|\mathcal C_{p_0,3Q}(f)\cdot\mathcal C_{q_0',3Q}(g)|.
\]
Iterating from $Q_0$, we obtain a $1/2$-sparse family
$\mathcal S$ with pairwise disjoint sets $E_Q$.
Since the cubes of level $k$ have total measure at most
$2^{-k}|Q_0|$, it follows that
\[
 \mathbf1_{Q_0}Tf=\sum_{Q\in\mathcal S}W_Q\quad\text{a.e.},
\]
with only finitely many nonzero terms almost everywhere.
By the triangle inequality and Tonelli's theorem, we obtain
\eqref{eq2c:weak}.

For each $Q\in\mathcal S$, choose $R_Q$ in one of the $3^n$
adjacent dyadic grids in Section~\ref{s3} such that
$3Q\subseteq R_Q$ and $\ell(R_Q)\lesssim\ell(Q)$.
Since the sets $E_Q\subseteq R_Q$ are pairwise disjoint and
$|E_Q|\gtrsim|R_Q|$, each $R_Q$ occurs with bounded multiplicity.
By extending the scalar test functions by zero and normalizing,
we have
\[
 \mathcal C_{u,3Q}(h)\subseteq\left(\frac{|R_Q|}{|3Q|}\right)^{1/u}\mathcal C_{u,R_Q}(h),\qquad 1\leq u<\infty.
\]
From \eqref{eq2c:weak} and \eqref{mixedmax} applied in each
grid, we deduce that, for bounded compactly supported
$f\in L^p(U^p)$ and $g\in L^{q'}(V^{-q'})$,
\[
 \int_{\mathbb R^n}|\langle Tf(x),g(x)\rangle|\,dx\lesssim K(U,V)\left(\sup_{|e|=1}[|U^{-1}e|^a]_{A_\infty}^{1/q}+\sup_{|e|=1}[|Ve|^b]_{A_\infty}^{1/p'}\right)\|f\|_{L^p(U^p)}\|g\|_{L^{q'}(V^{-q'})}.
\]
Take $g=Vh$, where $h$ is bounded and vanishes outside
$\{x\in\mathbb R^n:|x|+\|V(x)\|\leq N\}$.
Since $\langle Tf,Vh\rangle=\langle VTf,h\rangle$ and
$\|V^{-1}g\|_{q'}=\|h\|_{q'}$, by duality and the monotone
convergence theorem, we obtain \eqref{eq1weakop} for bounded
compactly supported $f\in L^p(U^p)$.
By density, $T$ extends uniquely to a bounded operator from
$L^p(U^p)$ to $L^q(V^q)$.

For compactly supported $f\in L^p(U^p)$, let
$f_N:=f\mathbf1_{\{|f|\leq N\}}$.
By dominated convergence, we have
\[
 f_N\longrightarrow f\quad\text{in both }L^p(U^p)\text{ and }L^{p_0}(\mathbb R^n;\mathbb C^d).
\]
By \eqref{locweak} applied componentwise to $f-f_N$, we find
that $Tf_N\to Tf$ in measure on every cube containing the
support of $f$. Since convergence in $L^q(V^q)$ implies local
convergence in measure, it follows that the extension coincides
almost everywhere with the original operator on such functions.

Finally, from \eqref{eq1weakop}, \eqref{dir} and
\eqref{standard}, we deduce the  one weight  estimate in
\textup{(ii)}.

It remains to prove the sharpness of the estimates in
\textup{(i)} and \textup{(ii)}.
We first prove that the exponent in \eqref{sp} is optimal even
for $\eta$-sparse families, with $\eta\in(0,1)$ fixed.
The same examples establish the sharpness of both directional
$A_\infty$ exponents in \eqref{mixedmax}.

Let $0<z<1/2$, $|x|_\infty:=\max_{1\leq i\leq n}|x_i|$ and
$Q_k:=[-2^{-k},2^{-k}]^n$ for $k\geq0$.
For each of the two matrix weights $X$ in \eqref{powers}, set
\begin{equation}\label{eq2c:fg}
 f(x):=|x|_\infty^{-n(1-z)/p}\mathbf1_{Q_0}(x)X(x)^{-1}e_1,\qquad g(x):=|x|_\infty^{-n(1-z)/q'}\mathbf1_{Q_0}(x)X(x)e_1,
\end{equation}
where $e_1$ is the first coordinate vector in $\mathbb C^d$.
By a direct integration, we have
\[
 \fint_{[-r,r]^n}|x|_\infty^\gamma\,dx=\frac{n}{n+\gamma}\,r^\gamma,\qquad r>0,\quad\gamma>-n.
\]
Taking $\gamma=-n(1-z)$ and $r=1$ and using \eqref{eq1rel},
we obtain
\[
 \|f\|_{L^p(X^p)}\|g\|_{L^{q'}(X^{-q'})}=\left(\frac{|Q_0|}{z}\right)^{1+\alpha/n}\sim z^{-1-\alpha/n}.
\]

For $x\neq0$, define $X_-$ and $X_+$ by the following formulas,
where the estimates hold uniformly in $z$.
\begin{equation}\label{powers}
 X_-(x):=|x|_\infty^{n(1-z)/a}I_d,\; K(X_-,X_-)\sim z^{-1/a},\quad X_+(x):=|x|_\infty^{-n(1-z)/b}I_d,\; K(X_+,X_+)\sim z^{-1/b}.
\end{equation}
Set $X_-(0)=X_+(0)=I_d$.
To verify \eqref{powers}, let $R_Q:=\sup_{x\in Q}|x|_\infty$.
For each fixed $\gamma_0>0$, uniformly in
$0\leq\gamma\leq\gamma_0$ and $0<z<1$, we have
\[
 \fint_Q|x|_\infty^\gamma\,dx\sim R_Q^\gamma,\qquad
 \fint_Q|x|_\infty^{-n(1-z)}\,dx
 \lesssim z^{-1}R_Q^{-n(1-z)}.
\]
Indeed, choose $i\in\{1,\ldots,n\}$ such that
$R_Q=\sup_{x\in Q}|x_i|$. Since $R_Q\geq\ell(Q)/2$, we have
\[
 \big|\{x\in Q:|x|_\infty\geq R_Q/2\}\big|
 \geq\ell(Q)^{n-1}\min\{\ell(Q),R_Q/2\}\geq|Q|/4.
\]
For the second estimate, if $R_Q\geq2\ell(Q)$, then
$|x|_\infty\geq R_Q-\ell(Q)\geq R_Q/2$ on $Q$.
Otherwise, $Q\subseteq[-R_Q,R_Q]^n$ and
$(2R_Q)^n\leq4^n|Q|$.
Thus, from
\[
 K(\omega I_d,\omega I_d)=\sup_Q\langle\omega^{-1}\rangle_{a,Q}\langle\omega\rangle_{b,Q},
\]
we deduce the upper bounds in \eqref{powers}. The lower bounds
follow by taking $Q=Q_0$.

Since $f$ and $g$ are nonnegative scalar multiples of $e_1$,
it follows from scalar duality that
\[
 |\mathcal C_{p_0,Q}(f)\cdot\mathcal C_{q_0',Q}(g)|=\langle f\rangle_{p_0,Q}\langle g\rangle_{q_0',Q}.
\]
From \eqref{range}, we deduce that
\[
 \frac1{q_0'}-\left(\frac1{q'}-\frac1a\right)=\frac1{p_0}-\left(\frac1p-\frac1b\right)=\frac1a+\frac1b>0.
\]
Hence, by the above integral formula, for $X=X_-$, we obtain
\[
 \langle f\rangle_{p_0,Q_k}=z^{-1/p_0}2^{kn(1-z)/p_0},\qquad \langle g\rangle_{q_0',Q_k}\sim\langle g\rangle_{1,Q_k}\sim2^{kn(1-z)(1/q'-1/a)},
\]
and, for $X=X_+$,
\[
 \langle g\rangle_{q_0',Q_k}=z^{-1/q_0'}2^{kn(1-z)/q_0'},\qquad \langle f\rangle_{p_0,Q_k}\sim\langle f\rangle_{1,Q_k}\sim2^{kn(1-z)(1/p-1/b)}.
\]

Choose $l\in\mathbb N$ such that $2^{-nl}\leq1-\eta$ and set
\[
 \widetilde Q_k:=[0,2^{-k})^n,\qquad \mathcal I_z:=\{k\in l\mathbb N:1\leq kz<2\},\qquad \mathcal S_z:=\{\widetilde Q_k:k\in\mathcal I_z\}.
\]
Since the sets $\widetilde Q_k\setminus\widetilde Q_{k+l}$,
$k\in\mathcal I_z$, are pairwise disjoint and have measure
$(1-2^{-nl})|\widetilde Q_k|$, it follows that $\mathcal S_z$
is an $\eta$-sparse  subfamily  of the standard dyadic grid.
By symmetry and \eqref{eq1form}, we have
\[
 \Lambda_{\mathcal S_z}(f,g)=\sum_{k\in\mathcal I_z}2^{-k(n+\alpha)}\langle f\rangle_{p_0,Q_k}\langle g\rangle_{q_0',Q_k}.
\]
Since
\[
 \frac1{p_0}+\frac1{q'}-\frac1a=\frac1{q_0'}+\frac1p-\frac1b=1+\frac\alpha n,\qquad \sum_{k\in\mathcal I_z}2^{-kz(n+\alpha)}\sim\#\mathcal I_z\sim_l z^{-1}
\]
for sufficiently small $z>0$, it follows from \eqref{powers} that
\begin{equation}\label{eq2c:negative}
 \frac{\Lambda_{\mathcal S_z}(f,g)}{\|f\|_{L^p(X_-^p)}\|g\|_{L^{q'}(X_-^{-q'})}}\sim_l z^{\alpha/n-1/p_0}=z^{-1/a-1/q}\sim K(X_-,X_-)^{1+a/q}
\end{equation}
for $X=X_-$ and
\begin{equation}\label{eq2c:positive}
 \frac{\Lambda_{\mathcal S_z}(f,g)}{\|f\|_{L^p(X_+^p)}\|g\|_{L^{q'}(X_+^{-q'})}}\sim_l z^{\alpha/n-1/q_0'}=z^{-1/b-1/p'}\sim K(X_+,X_+)^{1+b/p'}
\end{equation}
for $X=X_+$.
From \eqref{standard}, \eqref{eq2c:negative} and
\eqref{eq2c:positive}, we conclude that the exponent of
$[X^b]_{A_{a',b}}$ in \eqref{sp} is at least
\[
 \frac1b\left(1+\max\left\{\frac aq,\frac b{p'}\right\}\right).
\]
This proves the sharpness of \eqref{sp}.

For $0\leq\gamma\leq n\max\{a/b,b/a\}$, since
$R_Q^\gamma\lesssim\fint_Q|x|_\infty^\gamma\,dx$,
it follows from the definition of the Fujii--Wilson
characteristic that $[|\cdot|_\infty^\gamma]_{A_\infty}\lesssim1$.
Combining this with \eqref{dir}, \eqref{powers} and
$[w]_{A_\infty}\lesssim_t[w]_{A_t}$ for $t>1$, we obtain
\[
 \sup_{|e|=1}[|X_-^{-1}e|^a]_{A_\infty}=\sup_{|e|=1}[|X_+e|^b]_{A_\infty}\lesssim z^{-1},\qquad \sup_{|e|=1}[|X_-e|^b]_{A_\infty}+\sup_{|e|=1}[|X_+^{-1}e|^a]_{A_\infty}\lesssim1.
\]
Dividing \eqref{eq2c:negative} and \eqref{eq2c:positive}
by $K(X,X)$, we obtain lower bounds of order $z^{-1/q}$
and $z^{-1/p'}$, respectively.
Thus, the powers of the two $A_\infty$ characteristics in
\eqref{mixedmax} are optimal when the dependence on $K(U,V)$
is linear.

To prove the sharpness in \textup{(ii)}, we construct a
positive linear operator $T$ for which both lower bounds hold.
Let $z_j:=2^{-j}$ for $j\geq1$.
For $2^j\leq k<2^{j+1}$ and $1\leq v\leq\infty$, set
\[
 w_{k,v}(x):=z_j^{1/v}(2^k|x|_\infty)^{-n(1-z_j)/v},\qquad x\in Q_k\setminus\{0\},
\]
and set $w_{k,v}=0$ elsewhere. In particular,
$w_{k,\infty}=\mathbf1_{Q_k}$ almost everywhere.
By direct integration, we have $\langle w_{k,v}\rangle_{v,Q_k}=1$.
Let
\[
 (\varphi_k,\psi_k):=
 \begin{cases}
 (w_{k,p_0'},\mathbf1_{Q_k}),&j\text{ even},\\
 (\mathbf1_{Q_k},w_{k,q_0}),&j\text{ odd},
 \end{cases}
 \qquad
 Th(x):=\sum_{k=2}^\infty|Q_k|^{\alpha/n}\psi_k(x)\fint_{Q_k}\varphi_k(y)h(y)\,dy.
\]
The sum is finite for every $x\neq0$. Set $Th(0):=0$.

For $h\in L^{p_0}(\mathbb R^n)$, by H\"older's inequality,
we obtain
\[
 |Q_k|^{\alpha/n}\left|\fint_{Q_k}\varphi_k(y)h(y)\,dy\right|\leq|Q_k|^{\alpha/n-1/p_0}\|h\|_{p_0}\lesssim2^{k(n/p_0-\alpha)}\|h\|_{p_0}.
\]
Fix $x\neq0$ and a cube $D\ni x$. The $k$-th summand of
$T(h\mathbf1_{(3D)^c})$ can be nonzero on $D$ only if
$Q_k\cap D\neq\varnothing$ and $Q_k\setminus3D\neq\varnothing$.
In this case,
\[
 \ell(D)\leq2^{1-k},\qquad |x|_\infty\leq\ell(D)+2^{-k}\leq3\cdot2^{-k}.
\]
Since $|\psi_k(y)|\leq(2^{-k}/|y|_\infty)^{n/q_0}$ for
$y\neq0$ and $\langle\psi_k\rangle_{q_0,Q_k}=1$, it follows that
\[
 \langle\psi_k\rangle_{q_0,D}\leq
 \begin{cases}
 (2^{1-k}/|x|_\infty)^{n/q_0},&\ell(D)<|x|_\infty/2,\\
 (|Q_k|/|D|)^{1/q_0},&\ell(D)\geq|x|_\infty/2
 \end{cases}
 \ \lesssim\left(\frac{2^{-k}}{|x|_\infty}\right)^{n/q_0}.
\]
Here we used $|y|_\infty\geq|x|_\infty/2$ on $D$ in the
first case. Both estimates hold for $q_0=\infty$.

Since $\operatorname{osc}_{q_0}(u;D)\leq2\langle u\rangle_{q_0,D}$
and $\psi_k(x)=0$ for $2^{-k}<|x|_\infty$, by Minkowski's
inequality, we find that
\[
 |Th(x)|+T^\#_{q_0}h(x)\lesssim\|h\|_{p_0}|x|_\infty^{-n/q_0}\sum_{\substack{k\geq2\\2^{-k}\geq|x|_\infty/3}}2^{k(n/p_0-\alpha-n/q_0)}\lesssim|x|_\infty^{\alpha-n/p_0}\|h\|_{p_0}.
\]
The last inequality follows by summing the geometric series,
since
\[
 \frac{n}{p_0}-\alpha-\frac{n}{q_0}
 =n\left(\frac1a+\frac1b\right)>0.
\]
From $|\cdot|_\infty^{\alpha-n/p_0}\in
L^{np_0/(n-\alpha p_0),\infty}(\mathbb R^n)$, we deduce that
\[
 \|Th\|_{L^{np_0/(n-\alpha p_0),\infty}}+\|T^\#_{q_0}h\|_{L^{np_0/(n-\alpha p_0),\infty}}\lesssim\|h\|_{p_0}.
\]
Applying this estimate to $h\mathbf1_Q$, we conclude that
both operators satisfy \eqref{locweak} with
$\phi_A(\lambda)=C\lambda^{\alpha/n-1/p_0}$.

Finally, take $z=z_j$ in \eqref{eq2c:fg}, with $X=X_-$ for
even $j$ and $X=X_+$ for odd $j$.
For $2^j\leq k<2^{j+1}$, by direct integration, we have
\[
 \fint_{Q_k}w_{k,u'}(x)|x|_\infty^{-n(1-z_j)/u}\,dx=z_j^{-1/u}2^{kn(1-z_j)/u},\qquad 1\leq u<\infty.
\]
Thus, by the above estimates for the averages of $f$ and $g$,
we obtain
\[
 \left(\fint_{Q_k}\varphi_k(y)|f(y)|\,dy\right)\left(\fint_{Q_k}\psi_k(x)|g(x)|\,dx\right)\sim\langle f\rangle_{p_0,Q_k}\langle g\rangle_{q_0',Q_k}.
\]
Since $\mathcal I_{z_j}\subseteq[2^j,2^{j+1})$ and
$|Q_k|=2^n|\widetilde Q_k|$, it follows from positivity and Tonelli's
theorem  that
\[
 \int_{\mathbb R^n}\langle Tf(x),g(x)\rangle\,dx\gtrsim\sum_{k\in\mathcal I_{z_j}}|Q_k|^{1+\alpha/n}\langle f\rangle_{p_0,Q_k}\langle g\rangle_{q_0',Q_k}\gtrsim\Lambda_{\mathcal S_{z_j}}(f,g).
\]
From \eqref{eq2c:negative}, \eqref{eq2c:positive} and weighted
duality, we conclude that, for all sufficiently large $j$,
\[
 \|T\|_{L^p(X^p)\to L^q(X^q)}\gtrsim
 \begin{cases}
 K(X_-,X_-)^{1+a/q},&X=X_-,\quad j\text{ even},\\
 K(X_+,X_+)^{1+b/p'},&X=X_+,\quad j\text{ odd}.
 \end{cases}
\]
Since $T$ is independent of the test weight, the optimality
in \textup{(ii)} follows from \eqref{standard}.
\end{proof}

\section{Proof of Theorem~\ref{main}}\label{s3}

\hskip\parindent
In this subsection, we first establish local estimates for $e^{-tL}$ and $e^{-tL^*}$.
Then we apply these estimates to $L^{-\alpha/\kappa}$ and use
the chain decomposition in Section~\ref{s2} to prove
Theorem~\ref{main}.

\subsection{Local estimates for the semigroup and its adjoint}

\hskip\parindent
Let $E,F\subseteq\mathbb R^n$ be nonempty measurable sets such
that, for some $D>0$ and fixed constants $C_1,C_2,C_3>0$,
\[
 \operatorname{diam}(E)+\operatorname{diam}(F)\leq C_1D,\qquad C_2D\leq\operatorname{dist}(E,F)\leq C_3D.
\]
For $0<t^{1/\kappa}\leq D$ and $p_0\leq u\leq v\leq q_0$,
we claim that
\begin{equation}\label{sep}
 \|\mathbf1_F e^{-tL}\mathbf1_E\|_{L^u\to L^v}\lesssim D^{-n(1/u-1/v)}\left(\frac{t^{1/\kappa}}D\right)^\epsilon.
\end{equation}
Indeed, cover $F$ by a bounded number of cubes $J$ of side
length $cD$ centered in $F$, with $c>0$ sufficiently small
that $3J\cap E=\varnothing$. For each $J$, every annulus
$3^jJ\setminus3^{j-1}J$ meeting $E$ satisfies $j\geq2$ and
$3^j\ell(J)\sim D$. For $h$ supported in the intersection of
$E$ with such an annulus, by \eqref{ann} with $k=0$, we obtain
\[
 \|e^{-tL}h\|_{L^v(J)}\lesssim D^{n/v-n/u}\left(\frac D{t^{1/\kappa}}\right)^n\left(1+\frac D{t^{1/\kappa}}\right)^{-n-\epsilon}\|h\|_u\lesssim D^{n/v-n/u}\left(\frac{t^{1/\kappa}}D\right)^\epsilon\|h\|_u.
\]
Here we used $1+t^{1/\kappa}/\ell(J)\lesssim1$.
Since $E$ intersects at most $C$ annuli for each $J$,
summing first over $j$ and then over $J$ proves \eqref{sep}.

\begin{lemma}\label{mor}
Let
$
 (B_t,u,v)=(e^{-tL},p_0,q_0)$ or $(B_t,u,v)=(e^{-tL^*},q_0',p_0'),
$ 
and suppose that $v<\infty$. Then there exist $C,\sigma>0$
such that, for every $t>0$, every cube $P\subset\mathbb R^n$
and every $h\in L^u(\mathbb R^n)$,
\begin{equation}\label{morform}
 \|B_t h\|_{L^v(P)}\leq Ct^{-\frac n\kappa(\frac1u-\frac1v)}\min\left\{1,\left(\frac{\ell(P)}{t^{1/\kappa}}\right)^\sigma\right\}\|h\|_u.
\end{equation}
\end{lemma}

\begin{proof}
In either case, $1\leq u<v<\infty$ and
$1/u-1/v=1/p_0-1/q_0$.
By \eqref{global} with $k=0,1$ and duality, for $z>0$ and
$h\in L^u(\mathbb R^n)\cap L^2(\mathbb R^n)$, we have
\[
 \|B_z h\|_v+z\|\partial_z B_z h\|_v\lesssim z^{-\frac n\kappa(\frac1u-\frac1v)}\|h\|_u,\qquad \|B_z\|_{L^v\to L^v}\lesssim1.
\]
The derivative is taken in $L^2(\mathbb R^n)$.
For $B_z=e^{-zL^*}$, we test against functions in
$L^{p_0}(\mathbb R^n)\cap L^2(\mathbb R^n)$ and apply
\eqref{global} to $e^{-zL}$ and $zLe^{-zL}$.
This argument also can be applied when $q_0=\infty$ and $u=1$.

Fix $t>0$. By density and homogeneity, it suffices to consider
such $h$ with $t^{-\frac n\kappa(\frac1u-\frac1v)}\|h\|_u=1$.
Set
\[
 w(E):=\int_E|B_t h(x)|^v\,dx,\qquad E\subseteq\mathbb R^n\ \text{measurable}.
\]
Since $w(\mathbb R^n)\lesssim1$, it suffices to consider
$\ell(P)<t^{1/\kappa}$.
Let $s:=(A\ell(P))^\kappa$, where $A>1$ will be fixed below.
By analyticity and the semigroup property on $L^2(\mathbb R^n)$,
we have
\[
 (I-B_s)B_t h=-\int_t^{t+s}\partial_z B_z h\,dz.
\]
Testing against functions in
$L^{v'}(\mathbb R^n)\cap L^2(\mathbb R^n)$ and using the
derivative estimate, we obtain
\begin{equation}\label{eq3diff}
 \|(I-B_s)B_t h\|_v\lesssim\|h\|_u\int_t^{t+s}z^{-1-\frac n\kappa(\frac1u-\frac1v)}\,dz\leq\frac st=A^\kappa\left(\frac{\ell(P)}{t^{1/\kappa}}\right)^\kappa.
\end{equation}
By \eqref{global}, duality and H\"older's inequality, we find that
\[
 \|B_s(\mathbf1_P B_t h)\|_{L^v(P)}\leq C(A\ell(P))^{-n(1/u-1/v)}|P|^{1/u-1/v}w(P)^{1/v}=CA^{-n(1/u-1/v)}w(P)^{1/v}.
\]
Since $u<v$, we may fix $A>1$ sufficiently large that
$CA^{-n(1/u-1/v)}\leq1/2$.

For $j\geq1$, let $U_j(P):=2^jP\setminus2^{j-1}P$.
We claim that
\begin{equation}\label{eq3ring}
 \|B_s(\mathbf1_{U_j(P)}B_t h)\|_{L^v(P)}\lesssim_A2^{-j\epsilon}w(U_j(P))^{1/v}.
\end{equation}
For $2^j\leq8A$, this follows from the uniform $L^v$
boundedness of $B_s$.
For $2^j>8A$, we have
\[
 \operatorname{dist}(P,U_j(P))\sim2^j\ell(P),\qquad s^{1/\kappa}=A\ell(P)<2^j\ell(P).
\]
For $e^{-sL}$, we apply \eqref{sep} with both exponents
equal to $q_0$. For $e^{-sL^*}$, by duality, we apply
\eqref{sep} to $\mathbf1_{U_j(P)}e^{-sL}\mathbf1_P$
with both exponents equal to $p_0$. In either case, we obtain
\[
 \|\mathbf1_P B_s\mathbf1_{U_j(P)}\|_{L^v\to L^v}\lesssim\left(\frac{s^{1/\kappa}}{2^j\ell(P)}\right)^\epsilon=A^\epsilon2^{-j\epsilon}.
\]
This proves \eqref{eq3ring}.

Since $v<\infty$ and $B_s$ is bounded on $L^v(\mathbb R^n)$,
we have
\[
 B_t h=(I-B_s)B_t h+B_s(\mathbf1_P B_t h)
 +\sum_{j=1}^\infty B_s(\mathbf1_{U_j(P)}B_t h),
\]
with convergence in $L^v(\mathbb R^n)$.
From \eqref{eq3diff}, \eqref{eq3ring} and the choice of $A$,
we deduce that
\[
 w(P)^{1/v}\lesssim\sum_{j=1}^\infty2^{-j\epsilon}w(U_j(P))^{1/v}+\left(\frac{\ell(P)}{t^{1/\kappa}}\right)^\kappa.
\]
By H\"older's inequality, we have
\[
 \left(\sum_{j=1}^\infty2^{-j\epsilon}w(U_j(P))^{1/v}\right)^v\leq\left(\sum_{j=1}^\infty2^{-j\epsilon}\right)^{v-1}\sum_{j=1}^\infty2^{-j\epsilon}w(U_j(P)).
\]
Consequently, for some constants $C_4,C_5>0$,
\[
 w(P)\leq C_4\sum_{j=1}^\infty2^{-j\epsilon}\big[w(2^jP)-w(2^{j-1}P)\big]+C_5\left(\frac{\ell(P)}{t^{1/\kappa}}\right)^{\kappa v}.
\]

For every cube $P$, set
\[
 W(P):=\sum_{j=0}^\infty2^{-j\epsilon}w(2^jP)\leq\frac{w(\mathbb R^n)}{1-2^{-\epsilon}}\lesssim1.
\]
By absolute convergence, we have
\[
 \sum_{j=1}^\infty2^{-j\epsilon}\big[w(2^jP)-w(2^{j-1}P)\big]=(1-2^{-\epsilon})W(P)-w(P).
\]
Since $w(P)=W(P)-2^{-\epsilon}W(2P)$, it follows that
\[
 (1+C_4 2^{-\epsilon})W(P)\leq(1+C_4)2^{-\epsilon}W(2P)+C_5\left(\frac{\ell(P)}{t^{1/\kappa}}\right)^{\kappa v}.
\]
Thus, for $\ell(P)<t^{1/\kappa}$,
\[
 W(P)\leq\theta W(2P)+C\left(\frac{\ell(P)}{t^{1/\kappa}}\right)^{\kappa v},\qquad \theta:=\frac{1+C_4}{2^\epsilon+C_4}<1.
\]
Choose $0<\tau<\kappa v$ such that $2^\tau\theta<1$ and let
$m$ be the least positive integer with $2^m\ell(P)\geq t^{1/\kappa}$.
Since $2^j\ell(P)<t^{1/\kappa}$ for $0\leq j<m$, by iteration,
we obtain
\[
 w(P)\leq W(P)\leq\theta^m W(2^mP)+C\left(\frac{\ell(P)}{t^{1/\kappa}}\right)^\tau\sum_{j=0}^{m-1}(2^\tau\theta)^j\lesssim\left(\frac{\ell(P)}{t^{1/\kappa}}\right)^\tau,
\]
where $\theta^m\leq2^{-m\tau}\leq(\ell(P)/t^{1/\kappa})^\tau$.
By this and using homogeneity, we obtain
\eqref{morform} with $\sigma=\tau/v$.
\end{proof}

\subsection{A localized estimate for the fractional power}

\hskip\parindent
Let $\mathcal D_0$ be the standard dyadic grid.
Two cubes of the same side length are called neighbors if
their closures intersect. Let $\mathcal P$ consist of all
ordered pairs $(P,P')$ of nonneighboring cubes in $\mathcal D_0$
of the same side length whose dyadic parents are neighbors.
Then
\[
 D:=\ell(P)=\ell(P')\sim\operatorname{dist}(P,P').
\]
For bounded compactly supported scalar functions $f$ and $g$,
we claim that
\begin{equation}\label{eq3pair}
 \langle L^{-\alpha/\kappa}f,g\rangle=\lim_{J\to\infty}\sum_{\substack{(P,P')\in\mathcal P\\\ell(P)\geq2^{-J}}}\langle L^{-\alpha/\kappa}(f\mathbf1_P),g\mathbf1_{P'}\rangle.
\end{equation}

Choose a sufficiently large dyadic scale at which all pairs
of cubes intersecting the respective supports are neighbors.
Subdividing only neighboring pairs, we obtain the truncated
sum in \eqref{eq3pair} and a remainder over such pairs
of side length $2^{-J}$.

For each pair in the remainder, let $D=2^{-J}$ and
$\rho=t^{1/\kappa}$.
By the uniform $L^2$ boundedness of $e^{-tL}$ and
\eqref{global} with $(u,v)=(p_0,q_0)$, we have
\[
 |\langle e^{-tL}(f\mathbf1_P),g\mathbf1_{P'}\rangle|\lesssim D^n\min\left\{1,\left(\frac D\rho\right)^{n(1/p_0-1/q_0)}\right\}\|f\|_\infty\|g\|_\infty.
\]
Since $0<\alpha<n(1/p_0-1/q_0)$, by \eqref{eq1power}, we obtain
\[
 |\langle L^{-\alpha/\kappa}(f\mathbf1_P),g\mathbf1_{P'}\rangle|\lesssim D^n\|f\|_\infty\|g\|_\infty\int_0^\infty\rho^\alpha\min\left\{1,\left(\frac D\rho\right)^{n(1/p_0-1/q_0)}\right\}\frac{d\rho}{\rho}\lesssim_{f,g}D^{n+\alpha}.
\]
Since the supports are bounded and each cube has at most
$3^n$ neighbors, the remainder contains at most
$C_{f,g}2^{Jn}$ nonzero terms for $J\geq0$.
Thus the remainder is $O_{f,g}(2^{-J\alpha})$, which proves
\eqref{eq3pair}.
\eqref{eq3pair}.

Consider the $3^n$ dyadic grids
\[
 \mathcal D_z:=\left\{2^k\big([0,1)^n+i+(-1)^kz\big):k\in\mathbb Z,\ i\in\mathbb Z^n\right\},\qquad z\in\{0,1/3,2/3\}^n.
\]
For any cube $J_0$, choose $k\in\mathbb Z$ such that
$3\ell(J_0)<2^k\leq6\ell(J_0)$.
In each coordinate, the boundary points of the three translated
grids at this scale are separated by $2^k/3$.
Thus $J_0\subseteq Q$ for some $Q\in\mathcal D_z$ with
$\ell(Q)=2^k$.

By the definition of $\mathcal P$, for each $(P,P')\in\mathcal P$,
there exists a cube $J_0\supseteq P\cup P'$ with $\ell(J_0)=4D$.
Since $D$ is dyadic, $12D<2^k\leq24D$ implies $\ell(Q)=16D$.
Associate each pair with one such $Q$. Since $Q$ contains
at most $16^n$ cubes of $\mathcal D_0$ of side length $D$,
at most $16^{2n}$ ordered pairs correspond to $Q$.

For fixed $J$, let $\mathcal B_Q(f,g)$ denote the sum in
\eqref{eq3pair} over all pairs associated with $Q$ satisfying
$\ell(P)\geq2^{-J}$. Then
\[
 \mathcal B_Q(f,g)=\mathcal B_Q(f\mathbf1_Q,g\mathbf1_Q).
\]
All estimates below are uniform in $J$.

\begin{lemma}\label{lem3pair}
There exist $\sigma_-,\sigma_+\geq0$, with $\sigma_->0$ if
$p_0>1$ and $\sigma_+>0$ if $q_0<\infty$, such that, for all
subcubes $E,F$ of $Q$ and all bounded scalar functions $f,g$
on $Q$,
\begin{equation}\label{local}
 |\mathcal B_Q(f\mathbf1_E,g\mathbf1_F)|\lesssim|Q|^{-1/a-1/b}\left(\frac{\ell(E)}{\ell(Q)}\right)^{\sigma_-}\left(\frac{\ell(F)}{\ell(Q)}\right)^{\sigma_+}\|f\|_{L^{p_0}(E)}\|g\|_{L^{q_0'}(F)}.
\end{equation}
We may take $\sigma_-=0$ if $p_0=1$ and $\sigma_+=0$ if
$q_0=\infty$.
\end{lemma}

\begin{proof}
Fix a pair $(P,P')$ assigned to $Q$ and let $\rho:=t^{1/\kappa}$.
From \eqref{sep} for $P,P'$ and \eqref{global}, we deduce that
\begin{equation}\label{eq3basic}
 \|\mathbf1_{P'\cap F}e^{-tL}\mathbf1_{P\cap E}\|_{L^{p_0}\to L^{q_0}}\lesssim\rho^{-n(1/p_0-1/q_0)}\min\left\{1,\left(\frac\rho D\right)^{n(1/p_0-1/q_0)+\epsilon}\right\}.
\end{equation}
By duality, we have
\[
 \|\mathbf1_{P'\cap F}e^{-tL}\mathbf1_{P\cap E}\|_{L^{p_0}\to L^{q_0}}\leq\|\mathbf1_E e^{-tL^*}\|_{L^{q_0'}\to L^{p_0'}}.
\]
For $q_0=\infty$, we apply the $L^2$ adjoint identity and
take the supremum over $h\in L^1(\mathbb R^n)\cap L^2(\mathbb R^n)$
with $\|h\|_1\leq1$.

Let $s_-$ and $s_+$ be the exponents in Lemma~\ref{mor} for
$e^{-tL^*}$ and $e^{-tL}$, respectively, with $s_-=0$ if
$p_0=1$ and $s_+=0$ if $q_0=\infty$.
Applying Lemma~\ref{mor} on $E$ and $F$, respectively, and
using \eqref{global} at the endpoints, we obtain
\[
 \|\mathbf1_{P'\cap F}e^{-tL}\mathbf1_{P\cap E}\|_{L^{p_0}\to L^{q_0}}\lesssim\rho^{-n(1/p_0-1/q_0)}\min\left\{1,\left(\frac{\ell(E)}\rho\right)^{s_-},\left(\frac{\ell(F)}\rho\right)^{s_+}\right\}.
\]
Choose $0<\theta<1/2$ sufficiently small that
\[
 (1-2\theta)\left[n\left(\frac1{p_0}-\frac1{q_0}\right)+\epsilon\right]-\theta(s_-+s_+)>n\left(\frac1{p_0}-\frac1{q_0}\right)+\frac\epsilon2,
\]
and set $\sigma_-:=\theta s_-$ and $\sigma_+:=\theta s_+$.
By the choice of $\theta$, for every $r>0$, we have
\[
 r^{-\sigma_--\sigma_+}\min\left\{1,r^{(1-2\theta)[n(1/p_0-1/q_0)+\epsilon]}\right\}\leq\min\left\{1,r^{n(1/p_0-1/q_0)+\epsilon/2}\right\}.
\]
Taking the weighted geometric mean of \eqref{eq3basic} and the
estimates for $E$ and $F$ with weights $1-2\theta,\theta,\theta$,
respectively, and using $r=\rho/D$ and $D\sim\ell(Q)$, we obtain
\begin{equation}\label{eq3restricted}
 \|\mathbf1_{P'\cap F}e^{-tL}\mathbf1_{P\cap E}\|_{L^{p_0}\to L^{q_0}}\lesssim\rho^{-n(1/p_0-1/q_0)}\left(\frac{\ell(E)}{\ell(Q)}\right)^{\sigma_-}\left(\frac{\ell(F)}{\ell(Q)}\right)^{\sigma_+}\min\left\{1,\left(\frac\rho D\right)^{n(1/p_0-1/q_0)+\epsilon/2}\right\}.
\end{equation}
Applying \eqref{eq3restricted} in \eqref{eq1power} and
substituting $t=(Dr)^\kappa$, we obtain, up to the factor
$\kappa D^{\alpha-n(1/p_0-1/q_0)}/\Gamma(\alpha/\kappa)$,
the integral
\[
 \int_0^\infty r^{\alpha-n(1/p_0-1/q_0)}\min\left\{1,r^{n(1/p_0-1/q_0)+\epsilon/2}\right\}\frac{dr}{r}=\frac1{\alpha+\epsilon/2}+\frac1{n(1/p_0-1/q_0)-\alpha}<\infty.
\]
Since $D\sim\ell(Q)$, it follows from \eqref{eq1rel} that
\[
 D^{\alpha-n(1/p_0-1/q_0)}=D^{-n(1/a+1/b)}\sim|Q|^{-1/a-1/b}.
\]
Summing over the pairs about $Q$, we obtain \eqref{local}.
\end{proof}

\subsection{Matrix-weighted estimates and sharpness}
\label{sec3upper}
\begin{proof}[Proof of Theorem~\ref{main}]
We first establish the upper bounds in \textup{(i)} and
\textup{(ii)}.
Let $E,F$ be subcubes of $Q$. Suppose that
\[
 |\mathcal B_Q(\varphi,\psi)|\leq C_0\|\varphi\|_{L^{p_0}(Q)}\|\psi\|_{L^{q_0'}(Q)}
\]
for bounded scalar functions $\varphi,\psi$ supported in $E,F$,
respectively. For bounded $\mathbb C^N$-valued functions $h,k$
with the same support restrictions, set
$\mathcal B_Q(h,k):=\sum_{i=1}^N\mathcal B_Q(h_i,k_i)$.
We claim that
\begin{equation}\label{rank}
 |\mathcal B_Q(h,k)|\leq NC_0|Q|^{1/p_0+1/q_0'}|\mathcal C_{p_0,Q}(h)\cdot\mathcal C_{q_0',Q}(k)|.
\end{equation}
By the choice of a basis in the proof of \eqref{eq2c:weak},
for some $l\leq N$ and $v_j\in\mathcal C_{p_0,Q}(h)$, we have
\[
 h=\sum_{j=1}^l\langle h,v_j^*\rangle v_j,\qquad \big\langle\langle h,v_j^*\rangle\big\rangle_{p_0,Q}\leq1,\qquad \big\langle\langle k,v_j\rangle\big\rangle_{q_0',Q}\leq|\mathcal C_{p_0,Q}(h)\cdot\mathcal C_{q_0',Q}(k)|.
\]
Since $\langle h,v_j^*\rangle$ and $\langle k,v_j\rangle$
are supported in $E$ and $F$, respectively, applying the
scalar estimate, we obtain
\[
 |\mathcal B_Q(h,k)|=\left|\sum_{j=1}^l\mathcal B_Q(\langle h,v_j^*\rangle,\langle k,v_j\rangle)\right|\leq C_0\sum_{j=1}^l\|\langle h,v_j^*\rangle\|_{L^{p_0}(Q)}\|\langle k,v_j\rangle\|_{L^{q_0'}(Q)}.
\]
This proves \eqref{rank}.

For $m\in\mathbb Z_+$ and real-valued
$c\in L^1_{\mathrm{loc}}(\mathbb R^n)$, let
\begin{equation}\label{hm}
 H_m(x,y):=|c(x)-c(y)|^m\|V(x)U(y)^{-1}\|.
\end{equation}
For $K(U,U),K(V,V)<\infty$ and $B=cI_d$, we have
\[
 \|[V(x)^q]^{1/q}[B(x)-B(y)][U(y)^q]^{-1/q}\|=H_1(x,y).
\]
Thus the mixed oscillation of Cardenas and Isralowitz \cite{CI}
for $U^q,V^q$ is $[H_1]_{p',q}$.
Since $p'\leq a$ and $q\leq b$, it follows that
$[H_1]_{p',q}\leq[H_1]_{a,b}$, with equality when
$p_0=1$ and $q_0=\infty$.

Let $f,g$ be bounded compactly supported $\mathbb C^d$-valued
functions in $L^p(U^p)$ and $L^{q'}(V^{-q'})$, respectively.
For $m\geq1$, assume also that $f,g\in\mathcal T_c$. Set
\[
 \mathcal B_Q^m(f,g):=\sum_{j=0}^m(-1)^j\binom mj\mathcal B_Q(c^jf,c^{m-j}g),\qquad \widetilde f:=(c^jf)_{j=0}^m,\quad \widetilde g:=\left((-1)^j\binom mj c^{m-j}g\right)_{j=0}^m.
\]
By sesquilinearity and the binomial formula, we have
\[
 \mathcal B_Q^m(f,g)=\mathcal B_Q(\widetilde f,\widetilde g),\qquad \langle\widetilde f(y),\widetilde g(x)\rangle=[c(x)-c(y)]^m\langle f(y),g(x)\rangle.
\]
In particular,
\[
 |\langle\widetilde f(y),\widetilde g(x)\rangle|\leq H_m(x,y)|U(y)f(y)|\,|V(x)^{-1}g(x)|.
\]
For measurable $E'\subseteq E$ and $F'\subseteq F$, by
\eqref{local}, \eqref{rank} with $N=(m+1)d$ and the proof
of \eqref{eq2c:body}, we obtain
\begin{equation}\label{locw}
 |\mathcal B_Q^m(f\mathbf1_{E'},g\mathbf1_{F'})|\lesssim\left(\frac{\ell(E)}{\ell(Q)}\right)^{\sigma_-}\left(\frac{\ell(F)}{\ell(Q)}\right)^{\sigma_+}P_Q(|Uf|\mathbf1_{E'},|V^{-1}g|\mathbf1_{F'}),
\end{equation}
where $H=H_m$ in \eqref{P}. Here we used
\[
 \frac1{p_0}+\frac1{q_0'}-\frac1a-\frac1b=1+\frac\alpha n.
\]

For fixed $J$, only finitely many pairs in \eqref{eq3pair}
contribute. In each grid, apply the chain decomposition of
Section~\ref{s2} to $|Uf|$ and $|V^{-1}g|$ after normalization.
For a chain $Q_0\supsetneq\cdots\supsetneq Q_N$, set
\[
 Q_{N+1}:=\varnothing,\qquad E_i:=Q_i\setminus Q_{i+1}\quad(0\leq i\leq N),\qquad E_i:=\varnothing\quad(i>N).
\]
For $1\leq r<\infty$ and $\sigma>0$, by Minkowski's inequality
and the disjointness of the sets $E_i$, we have
\[
 \left\{\sum_{k=0}^N\left(\sum_{l\geq0}2^{-l\sigma}\|h\|_{L^r(E_{k+l})}\right)^r\right\}^{1/r}\leq\sum_{l\geq0}2^{-l\sigma}\left(\sum_{k=0}^N\|h\|_{L^r(E_{k+l})}^r\right)^{1/r}\leq\frac{\|h\|_{L^r(Q_0)}}{1-2^{-\sigma}}.
\]

\textbf{The case $1<p_0<q_0<\infty$.}
Suppose that $[H_m]_{a,b}<\infty$.
Since $Q_k=\bigcup_{i=k}^NE_i$ and
$\ell(Q_i)/\ell(Q_k)\leq2^{k-i}$ for $i\geq k$,
by \eqref{locw} and \eqref{holder} with $(A,B)=(a,b)$,
we find that
\begin{align*}
 |\mathcal B_{Q_k}^m(f,g)|
 &\leq\sum_{i,j=k}^N|\mathcal B_{Q_k}^m(f\mathbf1_{E_i},g\mathbf1_{E_j})|\\
 &\lesssim[H_m]_{a,b}\left(\sum_{l\geq0}2^{-l\sigma_-}\|Uf\|_{L^p(E_{k+l})}\right)
 \left(\sum_{l\geq0}2^{-l\sigma_+}\|V^{-1}g\|_{L^{q'}(E_{k+l})}\right).
\end{align*}
Since $\sigma_\pm>0$ and $\ell^{q'}\subseteq\ell^{p'}$,
by H\"older's inequality in $k$ with exponents $p,p'$ and
the above sequence estimate with $r=p,q'$, we obtain
\[
 \sum_{k=0}^N|\mathcal B_{Q_k}^m(f,g)|\lesssim\frac{[H_m]_{a,b}\|Uf\|_{L^p(Q_0)}\|V^{-1}g\|_{L^{q'}(Q_0)}}{(1-2^{-\sigma_-})(1-2^{-\sigma_+})}.
\]
Summing over all chains and grids, from \eqref{tops} and
homogeneity we deduce that
\[
 \sum_Q|\mathcal B_Q^m(f,g)|\lesssim[H_m]_{a,b}\|f\|_{L^p(U^p)}\|g\|_{L^{q'}(V^{-q'})}
\]
uniformly in $J$. Letting $J\to\infty$ in \eqref{eq3pair}
for each term of \eqref{eq1ad}, we obtain
\[
 |\langle(L^{-\alpha/\kappa})_c^m f,g\rangle|\lesssim[H_m]_{a,b}\|f\|_{L^p(U^p)}\|g\|_{L^{q'}(V^{-q'})}.
\]

For $f\in L^p(U^p)$ and $g\in L^{q'}(V^{-q'})$, set
\[
 h_l:=h\mathbf1_{\{|x|+|c(x)|+|h(x)|\leq l\}},\qquad h=f,g,
\]
omitting $|c(x)|$ for $m=0$.
By dominated convergence, $f_l\to f$ in $L^p(U^p)$ and
$g_l\to g$ in $L^{q'}(V^{-q'})$.
Thus the sesquilinear form extends uniquely by density.
By weighted duality, we obtain
\begin{equation}\label{joint}
 \|(L^{-\alpha/\kappa})_c^m f\|_{L^q(V^q)}\lesssim[H_m]_{a,b}\|f\|_{L^p(U^p)},\qquad 1<p_0<q_0<\infty.
\end{equation}

For two pairs of weights $(U_i,V_i)$, $i=1,2$, the corresponding
extensions coincide on the intersection of these domains.
Indeed, for each $f_l$, test both outputs against bounded
functions supported in
\[
 \{x\in\mathbb R^n:|x|+|c(x)|+\|V_1(x)^{-1}\|+\|V_2(x)^{-1}\|\leq N\}.
\]
Letting $N\to\infty$, we obtain equality almost everywhere.
Since convergence in $L^q(V_i^q)$ implies local convergence
in measure for $i=1,2$, the assertion follows as $l\to\infty$.

Taking $m=0$ in \eqref{joint}, we obtain \eqref{two} since
$[H_0]_{a,b}=K(U,V)$. For $U=V=X$, by \eqref{standard},
we obtain \eqref{one} with $\beta_L=1/b$.
This proves the upper bound in \textup{(i)} and that in
\textup{(ii)} for $1<p_0<q_0<\infty$.

\textbf{The endpoint cases.}
Let $m=0$ and $K(U,V)<\infty$.
Let $A,B$ be as in the proof of \eqref{bump}.
Suppose first that $p_0=1$, $q_0<\infty$ and the first
condition in \eqref{directions} holds. Let
\[
 \frac1i:=\frac1{p_0}-\frac1A=\frac1p+\frac1a-\frac1A>\frac1p.
\]
Decomposing $g$ over $E_j$ and applying \eqref{locw} and
\eqref{holder} with $(A,b)$, we have
\[
 |\mathcal B_{Q_k}(f,g)|\lesssim[H_0]_{A,b}|Q_k|^{1/p}\langle Uf\rangle_{i,Q_k}\sum_{l\geq0}2^{-l\sigma_+}\|V^{-1}g\|_{L^{q'}(E_{k+l})}.
\]
By H\"older's inequality, Lemma~\ref{chain},
the above sequence estimate and \eqref{bump}, we obtain
\begin{align*}
 \sum_{k=0}^N|\mathcal B_{Q_k}(f,g)|
 &\lesssim[H_0]_{A,b}\left(\frac1a-\frac1A\right)^{-1/q}
 \|Uf\|_{L^p(Q_0)}\|V^{-1}g\|_{L^{q'}(Q_0)}\\
 &\lesssim K(U,V)\left(\sup_{|e|=1}[|U^{-1}e|^a]_{A_\infty}\right)^{1/q}
 \|Uf\|_{L^p(Q_0)}\|V^{-1}g\|_{L^{q'}(Q_0)}.
\end{align*}
If $p_0>1$, $q_0=\infty$ and the second condition in
\eqref{directions} holds, let
\[
 \frac1j:=\frac1{q_0'}-\frac1B=\frac1{q'}+\frac1b-\frac1B>\frac1{q'}.
\]
Decomposing $f$ over $E_i$ and using \eqref{locw} and
\eqref{holder} with $(a,B)$, we find that
\[
 |\mathcal B_{Q_k}(f,g)|\lesssim[H_0]_{a,B}|Q_k|^{1/q'}\langle V^{-1}g\rangle_{j,Q_k}\sum_{l\geq0}2^{-l\sigma_-}\|Uf\|_{L^p(E_{k+l})}.
\]
Applying the same argument with exponents $p',p$ and the second
estimate in Lemma~\ref{chain}, we obtain
\begin{align*}
 \sum_{k=0}^N|\mathcal B_{Q_k}(f,g)|
 &\lesssim[H_0]_{a,B}\left(\frac1b-\frac1B\right)^{-1/p'}
 \|Uf\|_{L^p(Q_0)}\|V^{-1}g\|_{L^{q'}(Q_0)}\\
 &\lesssim K(U,V)\left(\sup_{|e|=1}[|Ve|^b]_{A_\infty}\right)^{1/p'}
 \|Uf\|_{L^p(Q_0)}\|V^{-1}g\|_{L^{q'}(Q_0)}.
\end{align*}
In both cases, we apply \eqref{tops}, \eqref{eq3pair} and
weighted duality as in the proof of \eqref{joint}.

For $p_0=1$ and $q_0=\infty$, assume \eqref{directions}.
By \eqref{locw} with $E'=E=F'=F=Q$, Proposition~\ref{pos}
and \eqref{bump}, we conclude that
\[
 \|L^{-\alpha/\kappa}f\|_{L^q(V^q)}\lesssim K(U,V)\left(\sup_{|e|=1}[|U^{-1}e|^a]_{A_\infty}^{1/q}+\sup_{|e|=1}[|Ve|^b]_{A_\infty}^{1/p'}\right)\|f\|_{L^p(U^p)}.
\]
Taking $U=V=X$ and applying \eqref{dir}, we obtain the
respective weight factors
\[
 K(X,X)^{1+a/q},\qquad K(X,X)^{1+b/p'},\qquad K(X,X)^{1+\max\{a/q,b/p'\}}.
\]
Since $a=p'$ if $p_0=1$ and $b=q$ if $q_0=\infty$, from
\eqref{standard} and the identities
\[
 \frac1q+\frac1{p'}=1-\frac\alpha n,\qquad \frac1q\left(1+\max\left\{\frac{p'}q,\frac q{p'}\right\}\right)=\left(1-\frac\alpha n\right)\max\left\{1,\frac{p'}q\right\},
\]
we deduce \eqref{one} with $\beta_L$ as in \eqref{opsharp}.
This completes the proof of the upper bounds in \textup{(ii)}.


It remains to prove the sharpness of the estimates in
\textup{(i)} and \textup{(ii)}.
Let $L=-\Delta_{\mathbb R^n}$ and $\kappa=2$.
By the spectral theorem, \textup{(A1)} holds.
The Gaussian bound $C_kt^{-n/2}e^{-c_k|x-y|^2/t}$ for the
kernel of $(tL)^ke^{-tL}$ implies \eqref{global} by Young's
inequality. For $f$ supported in $3^jQ\setminus3^{j-1}Q$,
$j\geq2$, set $D:=3^j\ell(Q)$. For $x\in Q$, we have
\[
 |(tL)^ke^{-tL}f(x)|\lesssim(D/\sqrt t)^ne^{-c_k'D^2/t}\langle f\rangle_{u,3^jQ\setminus3^{j-1}Q}.
\]
Thus \eqref{ann} holds for $1\leq u\leq v\leq\infty$ and any
$\epsilon>0$. By \eqref{eq1power}, $L^{-\alpha/2}=I_\alpha$
has kernel $c_{n,\alpha}|x-y|^{\alpha-n}$ with $c_{n,\alpha}>0$.

For $M>2$, set
\[
 X_M:=[1+(M-1)\mathbf1_{\{x_1>0\}}]I_d,\quad Q_-:=(-1,0)\times(0,1)^{n-1},\quad Q_+:=(1,2)\times(0,1)^{n-1}.
\]
Taking a cube centered at the origin in \eqref{mixed}, we have
\[
 2^{-1/a-1/b}M\leq K(X_M,X_M)\leq M.
\]
For $f:=\mathbf1_{Q_-}e_1$, since $|x-y|\sim1$ on
$Q_+\times Q_-$, it follows that
\[
 \|I_\alpha f\|_{L^q(X_M^q)}\geq M\|I_\alpha\mathbf1_{Q_-}\|_{L^q(Q_+)}\gtrsim M\sim K(X_M,X_M)\|f\|_{L^p(X_M^p)}.
\]
This proves the sharpness of \eqref{two} and of \eqref{one}
for $1<p_0<q_0<\infty$.

For $d=2$, the same sharpness conclusion holds for the
matrix weight
\[
 Y_M:=A\mathbf1_{\{x_1\leq0\}}+B\mathbf1_{\{x_1>0\}},
 \qquad A:=\operatorname{diag}(1,2),\quad
 B:=O\operatorname{diag}(M,1)O^*,
\]
where $O$ is the rotation through $\pi/4$.
Since $I_2\leq A,B\leq MI_2$, $Ae_1=e_1$ and
$|BA^{-1}e_1|=\sqrt{(M^2+1)/2}\geq M/\sqrt2$, we have
\[
 2^{-1/a-1/b-1/2}M\leq K(Y_M,Y_M)\leq M,\qquad
 \|I_\alpha f\|_{L^q(Y_M^q)}
 \geq\frac M{\sqrt2}\|I_\alpha\mathbf1_{Q_-}\|_{L^q(Q_+)}.
\]
For $d>2$, replace $A$ and $B$ by $A\oplus I_{d-2}$ and
$B\oplus I_{d-2}$, respectively.

For $p_0=1$, taking $X=X_-$ in \eqref{eq2c:fg}, by
\eqref{range}, we have
\[
 f(y)=|y|_\infty^{-n(1-z)}\mathbf1_{Q_0}(y)e_1,\qquad
 g(x)=|x|_\infty^{-\alpha(1-z)}\mathbf1_{Q_0}(x)e_1.
\]
For $q_0=\infty$, taking $X=X_+$ interchanges $f$ and $g$.
By symmetry and positivity of the kernel, in either case,
we obtain
\begin{align*}
 \langle I_\alpha f,g\rangle
 &\gtrsim\int_{Q_0}|x|_\infty^{\alpha z-n}
 \int_{\{|y|_\infty\leq|x|_\infty\}}
 |y|_\infty^{-n(1-z)}\,dy\,dx\\
 &=\frac{2^n}{z}\int_{Q_0}|x|_\infty^{(n+\alpha)z-n}\,dx
 =\frac{2^{2n}n}{(n+\alpha)z^2}.
\end{align*}
Here we used $|x-y|\leq2\sqrt n|x|_\infty$ for
$|y|_\infty\leq|x|_\infty$ and the integral formula in
Section~\ref{s2}. The pairing is justified by truncation
and monotone convergence.

From \eqref{eq2c:fg} and  \eqref{powers}, we deduce that
\[
 \frac{\langle I_\alpha f,g\rangle}{\|f\|_{L^p(X^p)}\|g\|_{L^{q'}(X^{-q'})}}\gtrsim z^{-1+\alpha/n}\sim
 \begin{cases}
 K(X_-,X_-)^{1+a/q},&p_0=1,\quad X=X_-,\\
 K(X_+,X_+)^{1+b/p'},&q_0=\infty,\quad X=X_+.
 \end{cases}
\]
Indeed, $1/a+1/q=1-\alpha/n$ when $p_0=1$ and
$1/b+1/p'=1-\alpha/n$ when $q_0=\infty$.
When both endpoints occur, we take the larger exponent.
By \eqref{standard}, we conclude that the exponent $\beta_L$
in \eqref{one} is optimal in all four cases.
\end{proof}

\section{Proof of Theorem~\ref{comthm}}\label{s4}

\hskip\parindent
In this section, $1<p_0<p<q<q_0<\infty$ and
$m\in\mathbb N$. We first lower the exponent $b$ in
\eqref{joint} and, under the additional hypotheses below,
also lower $a$.


\begin{lemma}\label{eq4bsemigroup}
There exists $q_1\in(q_0,\infty)$ such that, for every $t>0$,
\begin{equation}\label{sopen}
 \|e^{-tL}h\|_{q_1}\lesssim t^{-\frac n\kappa(\frac1{p_0}-\frac1{q_1})}\|h\|_{p_0},\qquad h\in L^{p_0}(\mathbb R^n).
\end{equation}
If $p_0>2$ or $e^{-tL^*}$ satisfies \eqref{ann} with $k=0$
and $(u,v)=(q_0',p_0')$, then there exists $p_1\in(1,p_0)$
such that, for every $t>0$,
\begin{equation}\label{eq4binput}
 \|e^{-tL}h\|_{q_0}\lesssim t^{-\frac n\kappa(\frac1{p_1}-\frac1{q_0})}\|h\|_{p_1},\qquad h\in L^{p_1}(\mathbb R^n).
\end{equation}
\end{lemma}

\begin{proof}
Fix $t>0$. By density and homogeneity, we may assume that
$h\in L^{p_0}(\mathbb R^n)\cap L^2(\mathbb R^n)$ and
$\|h\|_{p_0}=t^{n/(\kappa p_0)}$.
Since $p_0<q_0$, by the Hardy--Littlewood
maximal theorem and \eqref{global}, we have
\begin{equation}\label{eq4bZ}
 \|M_{p_0}(e^{-tL}h)\|_{q_0}\lesssim\|e^{-tL}h\|_{q_0}\lesssim t^{n/(\kappa q_0)}.
\end{equation}
We claim that, for every cube $P$,
\begin{equation}\label{eq4blocal}
 \langle e^{-tL}h\rangle_{q_0,P}\lesssim1+\operatorname*{ess\,inf}_{P}M_{p_0}(e^{-tL}h).
\end{equation}
For $\ell(P)\geq t^{1/\kappa}$, this follows from
\[
 \langle e^{-tL}h\rangle_{q_0,P}\leq\ell(P)^{-n/q_0}\|e^{-tL}h\|_{q_0}\lesssim\left(\frac{t^{1/\kappa}}{\ell(P)}\right)^{n/q_0}\leq1.
\]

Suppose that $\ell(P)<t^{1/\kappa}$. Fix $N\in\mathbb N$ with
$N\kappa>n/q_0$. For $1\leq j\leq N$, by \eqref{global},
we obtain
\[
 \langle e^{-j\ell(P)^\kappa L}(\mathbf1_{3P}e^{-tL}h)\rangle_{q_0,P}
 \lesssim\ell(P)^{-n/q_0}(j\ell(P)^\kappa)^{-\frac n\kappa(\frac1{p_0}-\frac1{q_0})}
 \|e^{-tL}h\|_{L^{p_0}(3P)}\lesssim\langle e^{-tL}h\rangle_{p_0,3P}.
\]
For $k\geq2$, by \eqref{ann} with derivative order zero,
we find that
\begin{align*}
 \langle e^{-j\ell(P)^\kappa L}(\mathbf1_{3^kP\setminus3^{k-1}P}e^{-tL}h)\rangle_{q_0,P}
 &\lesssim\max\left\{\left(\frac{3^k}{j^{1/\kappa}}\right)^n,
 \left(\frac{3^k}{j^{1/\kappa}}\right)^{n/p_0}\right\}
 \left(1+\frac{3^k}{j^{1/\kappa}}\right)^{-n-\epsilon}
 \langle e^{-tL}h\rangle_{p_0,3^kP}\\
 &\lesssim3^{-k\epsilon}\langle e^{-tL}h\rangle_{p_0,3^kP}.
\end{align*}
Here we used
\[
 \max\left\{\left(\frac{3^k}{j^{1/\kappa}}\right)^n,
 \left(\frac{3^k}{j^{1/\kappa}}\right)^{n/p_0}\right\}
 \left(1+\frac{3^k}{j^{1/\kappa}}\right)^{-n-\epsilon}
 \leq\left(\frac{3^k}{j^{1/\kappa}}\right)^{-\epsilon}
 =3^{-k\epsilon}j^{\epsilon/\kappa}.
\]
Since $e^{-tL}h\in L^{p_0}(\mathbb R^n)$, by \eqref{global} and
summation over the annuli, we obtain
\begin{equation}\label{eq4blow}
 \langle e^{-j\ell(P)^\kappa L}e^{-tL}h\rangle_{q_0,P}
 \lesssim_N\sum_{k\geq1}3^{-k\epsilon}\langle e^{-tL}h\rangle_{p_0,3^kP}
 \lesssim_N\operatorname*{ess\,inf}_{P}M_{p_0}(e^{-tL}h).
\end{equation}
By analyticity on $L^2(\mathbb R^n)$ and iterated
integration, we have
\[
 (I-e^{-\ell(P)^\kappa L})^Ne^{-tL}h=\int_{[0,\ell(P)^\kappa]^N}L^Ne^{-(t+z_1+\cdots+z_N)L}h\,dz_1\cdots dz_N.
\]
Testing  functions in
$L^{q_0'}(\mathbb R^n)\cap L^2(\mathbb R^n)$ and using
\eqref{global} with $k=N$, we obtain
\begin{align*}
 \langle(I-e^{-\ell(P)^\kappa L})^Ne^{-tL}h\rangle_{q_0,P}
 &\lesssim\ell(P)^{-n/q_0}\|h\|_{p_0}
 \int_{[0,\ell(P)^\kappa]^N}(t+z_1+\cdots+z_N)^{-N-\frac n\kappa(\frac1{p_0}-\frac1{q_0})}\,dz_1\cdots dz_N\\
 &\leq\ell(P)^{-n/q_0}\ell(P)^{N\kappa}t^{-N-\frac n\kappa(\frac1{p_0}-\frac1{q_0})}\|h\|_{p_0}\\
 &=\left(\frac{\ell(P)}{t^{1/\kappa}}\right)^{N\kappa-n/q_0}\leq1.
\end{align*}
From \eqref{eq4blow} and the identity
\[
 e^{-tL}h=(I-e^{-\ell(P)^\kappa L})^Ne^{-tL}h+\sum_{j=1}^N(-1)^{j+1}\binom Nj e^{-j\ell(P)^\kappa L}e^{-tL}h,
\]
we deduce \eqref{eq4blocal}.

Fix $x\in P$ and a cube $J\ni x$. If $|J\setminus3P|=0$,
then
\[
 \langle\mathbf1_{(3P)^c}e^{-tL}h\rangle_{p_0,J}=0.
\]
Otherwise, $\ell(J)\geq\ell(P)$ and $|P\setminus3J|=0$.
Hence
\[
 \langle\mathbf1_{(3P)^c}e^{-tL}h\rangle_{p_0,J}
 \leq3^{n/p_0}\langle e^{-tL}h\rangle_{p_0,3J}
 \leq3^{n/p_0}\operatorname*{ess\,inf}_{P}M_{p_0}(e^{-tL}h).
\]
Taking the supremum over all cubes $J\ni x$, we obtain
\[
 M_{p_0}(\mathbf1_{(3P)^c}e^{-tL}h)(x)
 \lesssim\operatorname*{ess\,inf}_{P}M_{p_0}(e^{-tL}h).
\]
By the Hardy--Littlewood maximal theorem and \eqref{eq4blocal}
on $3P$, we have
\[
 \langle M_{p_0}(e^{-tL}h)\rangle_{q_0,P}
 \lesssim\langle e^{-tL}h\rangle_{q_0,3P}+\operatorname*{ess\,inf}_{P}M_{p_0}(e^{-tL}h)
 \lesssim1+\operatorname*{ess\,inf}_{P}M_{p_0}(e^{-tL}h).
\]

Let $w:=(M_{p_0}(e^{-tL}h))^{q_0}$. From the last estimate and
\eqref{eq4bZ}, we deduce that
\[
 \fint_P(1+w)\lesssim\operatorname*{ess\,inf}_{P}(1+w),\qquad \int_{\mathbb R^n}w\lesssim t^{n/\kappa}.
\]
Since $[1+w]_{A_\infty}\leq[1+w]_{A_1}\lesssim1$,
by \cite[Theorem~2.3]{HPR}, for some $\eta>0$ independent
of $t,h$ and $P$, we have
\[
 \fint_P(1+w)^{1+\eta}\lesssim\left(\fint_P(1+w)\right)^{1+\eta}.
\]
Let $\mathcal P$ consist of the maximal dyadic cubes $P$
satisfying $\fint_Pw>1$. By maximality and dyadic
differentiation, we have
\[
 1<\fint_Pw\leq2^n\quad(P\in\mathcal P),\qquad w\leq1\quad\text{a.e. on }\mathbb R^n\setminus\bigcup_{P\in\mathcal P}P.
\]
Consequently,
\begin{align*}
 \int_{\mathbb R^n}w^{1+\eta}
 &\leq\int_{\mathbb R^n}w+\sum_{P\in\mathcal P}\int_P(1+w)^{1+\eta}
 \lesssim\int_{\mathbb R^n}w+\sum_{P\in\mathcal P}|P|\left(1+\fint_Pw\right)^{1+\eta}\\
 &\lesssim\int_{\mathbb R^n}w+\sum_{P\in\mathcal P}|P|
 \lesssim\int_{\mathbb R^n}w\lesssim t^{n/\kappa}.
\end{align*}
Taking $q_1=q_0(1+\eta)$ and using $|e^{-tL}h|\leq M_{p_0}(e^{-tL}h)$
almost everywhere, we obtain
\[
 \|e^{-tL}h\|_{q_1}\leq\left(\int_{\mathbb R^n}w^{1+\eta}\right)^{1/q_1}\lesssim t^{n/(\kappa q_1)}.
\]
By homogeneity and density, this proves \eqref{sopen}.

Suppose that $e^{-tL^*}$ satisfies the stated annular estimate.
By duality, \eqref{global} holds for $L^*$ throughout
$[q_0',p_0']$. Since the proof of \eqref{sopen} uses
\eqref{ann} only at the endpoints with $k=0$, applying the
same argument to $L^*$, we obtain some $v\in(p_0',\infty)$
such that
\[
 \|e^{-tL^*}\|_{L^{q_0'}\to L^v}\lesssim t^{-\frac n\kappa(\frac1{q_0'}-\frac1v)}.
\]
By duality, we obtain \eqref{eq4binput} with $p_1=v'$.

Finally, suppose that $p_0>2$. Choose $0<\theta<1$ and
$2<p_1<p_0$ such that
\[
 \frac1{p_0}=\frac{1-\theta}2+\frac\theta{q_0},\qquad \frac1{p_1}=\frac{1-\theta}2+\frac\theta{p_0}.
\]
By interpolation between the uniform $L^2$ estimate and
\eqref{global}, we have
\[
 \|e^{-tL}\|_{L^{p_1}\to L^{p_0}}\lesssim t^{-\frac{n\theta}\kappa(\frac1{p_0}-\frac1{q_0})}=t^{-\frac n\kappa(\frac1{p_1}-\frac1{p_0})}.
\]
From the semigroup property and \eqref{global}, we conclude that
\[
 \|e^{-tL}\|_{L^{p_1}\to L^{q_0}}\leq\|e^{-(t/2)L}\|_{L^{p_0}\to L^{q_0}}\|e^{-(t/2)L}\|_{L^{p_1}\to L^{p_0}}\lesssim t^{-\frac n\kappa(\frac1{p_1}-\frac1{q_0})}.
\]
This proves \eqref{eq4binput}.
\end{proof}

By Lemma~\ref{eq4bsemigroup}, for some $1<u\leq p_0$ and
$q_0<v<\infty$, we have
\[
 \|e^{-tL}\|_{L^u\to L^v}\lesssim t^{-\frac n\kappa(\frac1u-\frac1v)}.
\]
We may take $(u,v)=(p_0,q_1)$. If \eqref{eq4binput} holds,
by interpolation with \eqref{sopen}, we may take $u<p_0$
and $v>q_0$ simultaneously.

For $0<\theta<1$, let
\[
 \frac1{p_*}:=\frac{1-\theta}{p_0}+\frac\theta u,\qquad \frac1{q_*}:=\frac{1-\theta}{q_0}+\frac\theta v.
\]
Choose $\theta$ sufficiently small that
\[
 (1-\theta)\left[n\left(\frac1{p_0}-\frac1{q_0}\right)+\frac\epsilon2\right]-n\left(\frac1{p_*}-\frac1{q_*}\right)=(1-\theta)\frac\epsilon2-n\theta\left(\frac1u-\frac1v\right)>\frac\epsilon4.
\]
Interpolating \eqref{eq3restricted} with the global
$L^u$--$L^v$ estimate, we obtain \eqref{eq3restricted}
with $p_0,q_0,\sigma_\pm$ and $\epsilon/2$ replaced by
$p_*,q_*,(1-\theta)\sigma_\pm$ and $\epsilon/4$, respectively.
Set
\begin{equation}\label{relaxed}
 \frac1{a_*}:=\frac1{p_*}-\frac1p\geq\frac1a,\qquad \frac1{b_*}:=\frac1q-\frac1{q_*}>\frac1b.
\end{equation}
Since
\[
 0<\frac1{a_*}+\frac1{b_*}=\frac1{p_*}-\frac1{q_*}-\frac\alpha n<1,
\]
the integration in Lemma~\ref{lem3pair} and the proofs of
\eqref{rank} and \eqref{locw} apply with these exponents.
By H\"older's inequality first in $y$ and then in $x$, we obtain
\[
 |\mathcal B_Q^m(f\mathbf1_{E'},g\mathbf1_{F'})|\lesssim[H_m]_{a_*,b_*;Q}\left(\frac{\ell(E)}{\ell(Q)}\right)^{(1-\theta)\sigma_-}\left(\frac{\ell(F)}{\ell(Q)}\right)^{(1-\theta)\sigma_+}\|Uf\|_{L^p(E')}\|V^{-1}g\|_{L^{q'}(F')}.
\]
Since $(1-\theta)\sigma_\pm>0$, by the chain summation and
duality argument in the proof of \eqref{joint}, we conclude
that, whenever $[H_m]_{a_*,b_*}<\infty$,
\begin{equation}\label{eq4bjoint}
 \|(L^{-\alpha/\kappa})_c^m f\|_{L^q(V^q)}\lesssim[H_m]_{a_*,b_*}\|f\|_{L^p(U^p)}.
\end{equation}
Here $b_*<b$, and $a_*<a$ can be chosen whenever
\eqref{eq4binput} holds.

\begin{remark}\label{rem:necessity}
The estimate \eqref{eq4bjoint} also holds for $m=0$.
Let $X(x):=|x|_\infty^{-n/b}I_d$ for $x\neq0$ and $X(0):=I_d$.
Then $K(X,X)=\infty$ since $|x|_\infty^{-n}$ is not locally
integrable at the origin. For $U=V=X$, $1\leq r<\infty$ and $1\leq s<b$, applying the power estimates in the proof of
\eqref{powers} with $z=1-s/b$ and $\gamma=nr/b$, we obtain
\[
 [H_0]_{r,s;Q}
 =\left(\fint_Q|x|_\infty^{-ns/b}\,dx\right)^{1/s}
 \left(\fint_Q|y|_\infty^{nr/b}\,dy\right)^{1/r}
 \lesssim_{r,s}1.
\]
Taking $(r,s)=(a_*,b_*)$ and $(p',q)$, respectively, we obtain
the boundedness of $L^{-\alpha/\kappa}$ from $L^p(X^p)$ to
$L^q(X^q)$ and the strict inclusion in Remark~\ref{rem:power}.

The corresponding sparse form may be unbounded even for a
   cube. Indeed, let $Q=[0,1)^n$, $\mathcal S=\{Q\}$ and
\[
 f:=\mathbf1_{Q\setminus[0,1/2)^n}e_1,\qquad g_N(x):=|x|_\infty^{-n/q_0'}\mathbf1_{\{x\in Q:\,|x|_\infty>2^{-N}\}}e_1.
\]
Since $1/q_0'=1/q'+1/b$, we have
\[
 \|g_N\|_{L^{q'}(X^{-q'})}^{q'}=\int_Q|g_N(x)|^{q_0'}\,dx=n\int_{2^{-N}}^1\frac{dr}{r}=nN\log2.
\]
By scalar duality and $\|f\|_{L^p(X^p)}\sim1$, we obtain
\[
 \frac{\Lambda_{\mathcal S}(f,g_N)}{\|f\|_{L^p(X^p)}\|g_N\|_{L^{q'}(X^{-q'})}}\sim N^{1/q_0'-1/q'}=N^{1/b}\longrightarrow\infty
 \quad\text{as }N\to\infty.
\]
\end{remark}

\begin{lemma}\label{eq4bsymbol}
Let $1<A,B<\infty$, $1/A+1/B<1$ and
$c\in\mathrm{BMO}_\nu(\mathbb R^n)$ for a scalar weight $\nu$.
Suppose that $H>0$ is measurable and
\[
 \langle H\rangle_{B,P}\langle H^{-1}\rangle_{A,P}\leq K<\infty
\]
for every cube $P$. If $(mA)'<mt<mB$, then
\begin{equation}\label{direction}
 \big\langle |c-c_Q|^mH\big\rangle_{t,Q}\lesssim\|c\|_{\mathrm{BMO}_\nu}^m K\langle\nu^mH\rangle_{t,Q}
\end{equation}
for every cube $Q$, with the same integral convention for
$0<t<1$. If, in addition, for some $0<\rho\leq1$ and
$C_1>0$, we have
\[
 \langle H\rangle_{B(1+\rho),P}\langle H^{-1}\rangle_{A,P}
 \leq C_1K
\]
for every cube $P$, then
\begin{equation}\label{eq4bendpoint}
 \big\langle |c-c_Q|^mH\big\rangle_{B,Q}
 \lesssim C_1\rho^{-(m-1/B)}
 \|c\|_{\mathrm{BMO}_\nu}^m K\langle\nu^mH\rangle_{B,Q}.
\end{equation}
\end{lemma}

\begin{proof}
Applying \cite[Lemma~5.5]{LLO} to the family $\{Q\}$, we obtain
a sparse family $\mathcal S$ of dyadic subcubes of $Q$ such
that, almost everywhere on $Q$,
\[
 |c-c_Q|\lesssim\sum_{P\in\mathcal S}\langle c-c_P\rangle_{1,P}\mathbf1_P\leq\|c\|_{\mathrm{BMO}_\nu}\sum_{P\in\mathcal S}\langle\nu\rangle_{1,P}\mathbf1_P.
\]
We may assume that $\langle\nu^mH\rangle_{t,Q}<\infty$.
For nonnegative $h\in L^{(mt)'}(\mathbb R^n)$ supported in
$Q$, by H\"older's inequality, we have
\begin{align*}
 \langle\nu\rangle_{1,P}\langle H^{1/m}h\rangle_{1,P}
 &\leq\big(\langle H^{-1}\rangle_{A,P}\langle H\rangle_{B,P}\big)^{1/m}
 \langle\nu H^{1/m}\rangle_{(mA)',P}\langle h\rangle_{(mB)',P}\\
 &\leq K^{1/m}\langle\nu H^{1/m}\rangle_{(mA)',P}\langle h\rangle_{(mB)',P}.
\end{align*}
By sparseness, choose pairwise disjoint measurable sets
$E_P\subseteq P$ with $|E_P|\gtrsim|P|$.
It follows that
\begin{align*}
 \int_Q|c-c_Q|H^{1/m}h
 &\lesssim\|c\|_{\mathrm{BMO}_\nu}
 \sum_{P\in\mathcal S}|P|\langle\nu\rangle_{1,P}\langle H^{1/m}h\rangle_{1,P}\\
 &\lesssim\|c\|_{\mathrm{BMO}_\nu}K^{1/m}
 \sum_{P\in\mathcal S}\int_{E_P}M_{(mA)'}(\nu H^{1/m}\mathbf1_Q)M_{(mB)'}h\\
 &\leq\|c\|_{\mathrm{BMO}_\nu}K^{1/m}
 \|M_{(mA)'}(\nu H^{1/m}\mathbf1_Q)\|_{mt}\|M_{(mB)'}h\|_{(mt)'}.
\end{align*}
Since $(mA)'<mt$ and $(mB)'<(mt)'$, by the Hardy--Littlewood
maximal theorem and duality, we obtain
\[
 \|(c-c_Q)H^{1/m}\|_{L^{mt}(Q)}\lesssim\|c\|_{\mathrm{BMO}_\nu}K^{1/m}\|\nu H^{1/m}\|_{L^{mt}(Q)}.
\]
Taking the $m$-th power and dividing by $|Q|^{1/t}$ proves
\eqref{direction}.

For \eqref{eq4bendpoint}, replacing $B$ by $B(1+\rho)$
in the H\"older estimate and taking $t=B$, we obtain the
factor $(C_1K)^{1/m}$ in place of $K^{1/m}$.
Since $(mA)'<mB$, only the second maximal operator
depends on $\rho$.
Let $u:=(mB)'$ and $v:=(mB(1+\rho))'$. Then
\[
 1<v<u,\qquad \frac{u}{u-v}=\frac{mB(1+\rho)-1}{\rho},\qquad \frac1v-\frac1u=\frac{\rho}{mB(1+\rho)}.
\]
By the Hardy--Littlewood maximal theorem, we find that
\[
 \|M_vh\|_u\lesssim\left(\frac{u}{u-v}\right)^{1/v}\|h\|_u\lesssim\rho^{-1/u}\rho^{-\rho/[mB(1+\rho)]}\|h\|_u\lesssim\rho^{-1/u}\|h\|_u.
\]
Since $\sup_{0<\rho\leq1}\rho^{-\rho}<\infty$ and
$m/u=m-1/B$, taking the $m$-th power, we obtain
\eqref{eq4bendpoint}.
\end{proof}

\begin{proof}[Proof of Theorem~\ref{comthm}]
We first establish the upper bound in \textup{(i)}.
Let $U,V,\nu$ be as in Theorem~\ref{comthm}\textup{(i)}.
For every $e\in\mathbb C^d\setminus\{0\}$, by \eqref{dir},
we have
\[
 \langle Ve\rangle_{b,Q}\big\langle |Ve|^{-1}\big\rangle_{a,Q}\leq K(V,V),\qquad \langle U^{-1}e\rangle_{a,Q}\big\langle|U^{-1}e|^{-1}\big\rangle_{b,Q}\leq K(U,U).
\]
Since $U^{-1}V=(VU^{-1})^*$, it follows from \eqref{eq1nu} that
\[
 \nu^m|Ve|\leq\nu^m\|VU^{-1}\|\,|Ue|=|Ue|,\qquad \nu^m|U^{-1}e|\leq\nu^m\|U^{-1}V\|\,|V^{-1}e|=|V^{-1}e|.
\]
By \eqref{relaxed} and $1/a_*+1/b_*<1$, we have
$(ma)'<mb_*<mb$. Applying \eqref{direction} in
Lemma~\ref{eq4bsymbol} with $H=|Ve|$ and
$(A,B,t)=(a,b,b_*)$, we obtain
\begin{equation}\label{eq4bV}
 \big\langle|c-c_Q|^m|Ve|\big\rangle_{b_*,Q}\lesssim\|c\|_{\mathrm{BMO}_\nu}^m K(V,V)\langle Ue\rangle_{b,Q}.
\end{equation}

If $a_*<a$, then $(mb)'<ma_*<ma$, so \eqref{direction}
applies with $H=|U^{-1}e|$ and $(A,B,t)=(b,a,a_*)$.
If $a_*=a$, by \eqref{dir}, we have
\[
 [|U^{-1}e|^a]_{A_\infty}\lesssim[|U^{-1}e|^a]_{A_{1+a/b}}\leq K(U,U)^a.
\]
From \cite[Theorem~2.3]{HPR}, we deduce that, for sufficiently
small $c_{n,a,b}>0$,
\[
 \langle U^{-1}e\rangle_{a(1+\rho),Q}\lesssim\langle U^{-1}e\rangle_{a,Q},\qquad \rho:=c_{n,a,b}K(U,U)^{-a}\in(0,1].
\]
Thus \eqref{eq4bendpoint} in Lemma~\ref{eq4bsymbol} applies
with $(A,B)=(b,a)$ and $K=K(U,U)$. Since
\[
 K(U,U)\rho^{-(m-1/a)}\lesssim K(U,U)^{1+a(m-1/a)}=K(U,U)^{ma},
\]
we conclude in both cases that
\begin{equation}\label{eq4bU}
 \big\langle|c-c_Q|^m|U^{-1}e|\big\rangle_{a_*,Q}\lesssim\|c\|_{\mathrm{BMO}_\nu}^m\langle V^{-1}e\rangle_{a,Q}
 \begin{cases}
 K(U,U)^{ma},&a_*=a,\\
 K(U,U),&a_*<a.
 \end{cases}
\end{equation}
Fix a cube $Q$, by \eqref{hm}, we have
\[
 H_m(x,y)\leq2^{m-1}\big(|c(x)-c_Q|^m+|c(y)-c_Q|^m\big)H_0(x,y).
\]
Let $\{u_i\}_{i=1}^d$ and $\{v_i\}_{i=1}^d$ be the bases
in \eqref{eq2c:basis} for the pairs $(U,U)$ and $(V,V)$,
respectively. For either basis $\{e_i\}_{i=1}^d$, expanding
$U(y)^{-1}z$ as in the proof of \eqref{bump}, we have
\[
 H_0(x,y)\leq\sum_{i=1}^d|V(x)e_i|\,|U(y)^{-1}e_i^*|.
\]
By Minkowski's inequality, \eqref{eq4bV} and \eqref{eq2c:basis},
we obtain
\begin{align*}
 \big[|c(x)-c_Q|^mH_0\big]_{a_*,b_*;Q}
 &\leq\sum_{i=1}^d\big\langle |c-c_Q|^m|Vu_i|\big\rangle_{b_*,Q}
 \langle U^{-1}u_i^*\rangle_{a_*,Q}\\
 &\lesssim\|c\|_{\mathrm{BMO}_\nu}^m K(V,V)
 \sum_{i=1}^d\langle Uu_i\rangle_{b,Q}\langle U^{-1}u_i^*\rangle_{a,Q}\\
 &\lesssim\|c\|_{\mathrm{BMO}_\nu}^m K(U,U)K(V,V).
\end{align*}
Similarly, by \eqref{eq4bU} and \eqref{eq2c:basis}, we have
\begin{align*}
 \big[|c(y)-c_Q|^mH_0\big]_{a_*,b_*;Q}
 &\leq\sum_{i=1}^d\langle Vv_i\rangle_{b_*,Q}
 \big\langle |c-c_Q|^m|U^{-1}v_i^*|\big\rangle_{a_*,Q}\\
 &\lesssim\|c\|_{\mathrm{BMO}_\nu}^m K(V,V)
 \begin{cases}
 K(U,U)^{ma},&a_*=a,\\
 K(U,U),&a_*<a.
 \end{cases}
\end{align*}
Since $K(U,U)\geq1$, taking the supremum over all cubes $Q$
and applying \eqref{eq4bjoint} proves \eqref{bloom}.

Next we prove the upper bounds in \textup{(ii)} and
\textup{(iii)}. For $1<p_0\leq2$, taking $U=V=X$ in
\eqref{bloom} and using \eqref{standard}, we obtain
the first estimate in \eqref{comsharp}.
If $p_0>2$ or the additional assumption in \textup{(iii)}
holds, by Lemma~\ref{eq4bsemigroup}, we may choose
$a_*<a$ and $b_*<b$. Let
\[
 \frac1u:=\frac1{a_*}-\frac1a,\qquad \frac1v:=\frac1{b_*}-\frac1b.
\]
By H\"older's inequality first in $y$ and then in $x$, we have
\[
 \big[|c(y)-c_Q|^mH_0\big]_{a_*,b_*;Q}\leq\langle c-c_Q\rangle_{mu,Q}^m[H_0]_{a,b;Q},
\]
and
\[
 \big[|c(x)-c_Q|^mH_0\big]_{a_*,b_*;Q}\leq\langle c-c_Q\rangle_{mv,Q}^m[H_0]_{a,b;Q}.
\]
From the John--Nirenberg inequality, we deduce that
\[
 [H_m]_{a_*,b_*;Q}\lesssim[H_0]_{a,b;Q}\left(\langle c-c_Q\rangle_{mu,Q}^m+\langle c-c_Q\rangle_{mv,Q}^m\right)\lesssim K(X,X)\|c\|_{\mathrm{BMO}}^m.
\]
From \eqref{eq4bjoint} and \eqref{standard}, we obtain the
asserted upper bounds in \textup{(ii)} and \textup{(iii)}.
From \eqref{eq4bjoint} and \eqref{standard}, we obtain the
asserted upper bounds in \textup{(ii)} and \textup{(iii)}.

It remains to prove the sharpness of the estimates in
\textup{(i)}--\textup{(iii)}. We divide the proof into
four steps.

\textbf{Step 1. The fractional integral.}
Let $L=-\Delta_{\mathbb R^n}$ and $\kappa=2$.
By the Gaussian kernel estimate in Subsection~\ref{sec3upper},
the additional hypothesis in \textup{(iii)} holds.
With $X_M,Q_\pm$ and $f$ as in that subsection, set
$c:=\mathbf1_{\{x_1>0\}}$.
Since $\|c\|_{\mathrm{BMO}}\leq1$ and $c(x)-c(y)=1$ on
$Q_+\times Q_-$, we have
\[
 \|(I_\alpha)_c^m f\|_{L^q(X_M^q)}\geq M\|I_\alpha\mathbf1_{Q_-}\|_{L^q(Q_+)}\gtrsim K(X_M,X_M)\|f\|_{L^p(X_M^p)}.
\]
By \eqref{standard}, this proves sharpness whenever the
upper exponent is $1/b$.

For $A,B\geq1$, set $D_1:=\{x\in\mathbb R^n:0<x_1<3\}$,
$D_2:=\{x\in\mathbb R^n:1<x_1<2\}$ and
\[
 U:=[1+(A-1)\mathbf1_{D_1}]I_d,\qquad V:=[1+(B-1)\mathbf1_{D_2}]I_d,\qquad c:=A^{1/m}\mathbf1_{D_1}.
\]
As in Subsection~\ref{sec3upper}, $K(U,U)\sim A$ and
$K(V,V)\sim B$. If $0<|Q\cap D_1|<|Q|$, then
\[
 |Q\cap D_2|\leq|Q\cap(D_1\setminus D_2)|.
\]
Indeed, if $|Q\cap D_2|>0$, then the projection of $Q$
onto the first coordinate axis contains either $(0,1)$
or $(2,3)$. Since $\nu=A^{1/m}$ on $D_1\setminus D_2$,
it follows that
\[
 \int_Q|c-c_Q|\leq2A^{1/m}|Q\cap D_1|\leq4A^{1/m}|Q\cap(D_1\setminus D_2)|\leq4\nu(Q).
\]
On all other cubes $c$ is constant almost everywhere.
Thus $\|c\|_{\mathrm{BMO}_\nu}\leq4$ independently of $A,B$.
For $f=\mathbf1_{Q_-}e_1$, we obtain
\[
 \|(I_\alpha)_c^m f\|_{L^q(V^q)}\geq AB\|I_\alpha\mathbf1_{Q_-}\|_{L^q(Q_+)}\gtrsim K(U,U)K(V,V)\|f\|_{L^p(U^p)}.
\]
Varying $A$ and $B$ independently proves the sharpness of both
powers in the product. Taking $A=1$ also proves the sharpness
of the power of $K(V,V)$ in \eqref{bloom} for $1<p_0\leq2$.

\textbf{Step 2. Construction of the operator for
$1<p_0\leq2$.}
Fix $\kappa>0$ and $0<\epsilon_0<\min\{\kappa,n/p_0'\}$.
Let $\{h_I^\gamma\}_{I,\gamma}$ be the standard orthonormal
basis of $L^2(\mathbb R^n)$ consisting of mean zero Haar
functions. Define the positive self-adjoint operator $L_0$ by
\[
 L_0h_I^\gamma:=\ell(I)^{-\kappa}h_I^\gamma,\qquad \mathcal D(L_0):=\left\{f\in L^2:\sum_{I,\gamma}\ell(I)^{-2\kappa}|\langle f,h_I^\gamma\rangle|^2<\infty\right\}.
\]
For $l\in2^{\mathbb Z}$, let $\mathbb E_l$ denote the dyadic
conditional expectation at side length $l$.

For $j\geq j_0$ sufficiently large, set
\[
 J_j:=[2^j,2^j+1)\times[0,1)^{n-1},\qquad N_j:=\lfloor2^{j\epsilon_0p_0'}\rfloor,\qquad \mathcal F_{j,0}:=\{J_j\}.
\]
For each $D\in\mathcal F_{j,k}$, select one dyadic subcube
$I_D$ of side length $2^{-j}\ell(D)$.
The remaining subcubes at this scale form $\mathcal F_{j,k+1}$
as $D$ ranges over $\mathcal F_{j,k}$. Let
\[
 \mathcal F_j:=\bigcup_{k=0}^{N_j-1}\mathcal F_{j,k},\qquad \mathcal F:=\bigcup_{j\geq j_0}\mathcal F_j,\qquad E_j:=\bigcup_{D\in\mathcal F_j}I_D.
\]
The selected cubes $I_D$, $D\in\mathcal F$, are pairwise
disjoint. Since $\epsilon_0p_0'<n$, we have
$N_j2^{-jn}\to0$. Thus, for $j_0$ sufficiently large and
$0\leq k<N_j$,
\[
 1\geq(1-2^{-jn})^k\geq1-N_j2^{-jn}\geq1/2.
\]
Consequently,
\begin{equation}\label{mass}
 |E_j|=2^{-jn}\sum_{k=0}^{N_j-1}(1-2^{-jn})^k\sim N_j2^{-jn}\sim2^{-j(n-\epsilon_0p_0')},\qquad 2^{j(n/p_0'-\epsilon_0)}\sim|E_j|^{-1/p_0'}.
\end{equation}

Let $h_I:=\mathbf1_{I_-}-\mathbf1_{I_+}$, where $I_-$ and
$I_+$ denote the left and right halves of $I$ along the
first coordinate, respectively.
Define
\[
 P_D f:=\frac{2^{j(n/p_0'-\epsilon_0)}}{|D|}\mathbf1_D\int_{I_D}h_{I_D}(y)f(y)\,dy\quad(D\in\mathcal F_j),\qquad Pf:=\sum_{D\in\mathcal F}P_D f.
\]
For $p_0\leq u\leq\infty$, by H\"older's inequality, we have
\[
 \|P_D f\|_u\leq2^{j(n/p_0'-\epsilon_0)}|D|^{-1/u'}|I_D|^{1/u'}\|f\|_{L^u(I_D)}=2^{j(n/p_0'-\epsilon_0)-jn/u'}\|f\|_{L^u(I_D)}.
\]
For any $\mathcal G\subseteq\mathcal F$, by disjointness
within each $\mathcal F_{j,k}$, H\"older's inequality in $k$
and \eqref{mass}, we obtain
\begin{align*}
 \left\|\sum_{D\in\mathcal G\cap\mathcal F_j}P_D f\right\|_u
 &\leq2^{j(n/p_0'-\epsilon_0)-jn/u'}
 \sum_{k=0}^{N_j-1}\left(\sum_{D\in\mathcal F_{j,k}}
 \|f\|_{L^u(I_D)}^u\right)^{1/u}\\
 &\leq2^{j(n/p_0'-\epsilon_0)-jn/u'}N_j^{1/u'}
 \left(\sum_{D\in\mathcal F_j}\|f\|_{L^u(I_D)}^u\right)^{1/u}\\
 &=2^{j(n/p_0'-\epsilon_0)}(N_j2^{-jn})^{1/u'}
 \|f\|_{L^u(E_j)}\\
 &\lesssim|E_j|^{1/u'-1/p_0'}\|f\|_{L^u(E_j)},
\end{align*}
with the usual supremum for $u=\infty$.
Since $1/u'\geq1/p_0'$ and the cubes $J_j$ are pairwise
disjoint, all subseries are uniformly bounded on $L^u$.

For $u<\infty$, by disjointness, we have
\[
 \left\|\sum_{j\geq J}\sum_{D\in\mathcal G\cap\mathcal F_j}P_D f\right\|_u^u\lesssim\sum_{j\geq J}\|f\|_{L^u(E_j)}^u\longrightarrow0
 \quad\text{as }J\to\infty.
\]
For $u=\infty$, since $1-1/p_0'=1/p_0$, it follows that
\[
 \left\|\sum_{j\geq J}\sum_{D\in\mathcal G\cap\mathcal F_j}P_D f\right\|_\infty\lesssim\sup_{j\geq J}|E_j|^{1/p_0}\|f\|_\infty\longrightarrow0.
\]
Thus the series converges in $L^u$ for every $p_0\leq u\leq\infty$.

By construction, for any $D,D'\in\mathcal F$, either
$D\cap I_{D'}=\varnothing$ or $I_{D'}\subseteq D$.
The same holds for every dyadic ancestor of $D$.
Thus, both $\mathbf1_D$ and $\mathbb E_l\mathbf1_D$ are
constant on $I_{D'}$. By the cancellation of the Haar
functions and convergence in $L^2(\mathbb R^n)$, we obtain
\begin{equation}\label{eq4h:nil}
 P^2=0,\qquad P\mathbb E_lP=0,\qquad l\in2^{\mathbb Z}.
\end{equation}
Since $p_0\leq2$, $P$ is bounded on $L^2$ and
$(I+P)^{-1}=I-P$. Set
\[
 L:=(I-P)L_0(I+P),\qquad \mathcal D(L):=(I-P)\mathcal D(L_0).
\]
Since $L$ is similar to $L_0$, it is densely defined and closed, 
 and admits a bounded $H^\infty$
functional calculus on $L^2(\mathbb R^n)$.
Thus \textup{(A1)} holds.

Let $\widehat J_j$ be the dyadic parent of $J_j$.
By orthogonality, we have
\[
 Ph_{\widehat J_j}=0,\qquad Ph_{I_{J_j}}=2^{j(n/p_0'-\epsilon_0)-jn}\mathbf1_{J_j}.
\]
The eigenvectors $(I-P)h_{I_{J_j}}$ and $(I-P)h_{\widehat J_j}$
correspond to the distinct eigenvalues $2^{j\kappa}$ and
$2^{-\kappa}$. Since $h_{\widehat J_j}=1$ on $J_j$, it follows that
\[
 \langle(I-P)h_{I_{J_j}},(I-P)h_{\widehat J_j}\rangle=-2^{j(n/p_0'-\epsilon_0)-jn}\neq0.
\]
Thus $L$ is nonsymmetric.

\textbf{Step 3. Verification of \textup{(A2)}.}
All sums in $l,\rho$ below are over dyadic scales.
For $k\in\mathbb Z_+$ and $t>0$, we claim that
\begin{equation}\label{haar}
 (tL)^ke^{-tL}=\sum_l a_l(t,k)(I-P)\mathbb E_l(I+P),\qquad a_l(t,k):=\left(\frac{t}{(2l)^\kappa}\right)^ke^{-t/(2l)^\kappa}-\left(\frac t{l^\kappa}\right)^ke^{-t/l^\kappa}.
\end{equation}
By the mean value theorem applied to $r^ke^{-r}$ for
$l\geq t^{1/\kappa}$ and exponential decay for
$l<t^{1/\kappa}$, for every $\beta>0$, we have
\begin{equation}\label{eq4h:coef}
 |a_l(t,k)|\leq C_{k,\beta}\min\left\{\left(\frac{t^{1/\kappa}}l\right)^\kappa,\left(\frac l{t^{1/\kappa}}\right)^\beta\right\}.
\end{equation}
Thus the series in \eqref{haar} converges in $L^2$. Since
$\mathbb E_lh_I^\gamma=\mathbf1_{\{l<\ell(I)\}}h_I^\gamma$,
by summation, we have
\[
 \sum_l a_l(t,k)\mathbb E_l h_I^\gamma=\left(\sum_{l<\ell(I)}a_l(t,k)\right)h_I^\gamma=\left(\frac{t}{\ell(I)^\kappa}\right)^ke^{-t/\ell(I)^\kappa}h_I^\gamma.
\]
This proves the expansion for $L_0$ and hence \eqref{haar}
by similarity.

Fix $\beta>n/p_0$. For $-\beta<\lambda<\kappa$, by
\eqref{eq4h:coef} and geometric summation, we obtain
\[
 \sum_l|a_l(t,k)|l^\lambda\lesssim t^{-\beta/\kappa}\sum_{l<t^{1/\kappa}}l^{\beta+\lambda}+t\sum_{l\geq t^{1/\kappa}}l^{\lambda-\kappa}\lesssim t^{\lambda/\kappa}.
\]
Since $\mathbb E_lP_D=P_D$ for $l\leq\ell(D)$ and
$P_D\mathbb E_l=\mathbf1_{\{l<\ell(I_D)\}}P_D$, it follows from
\eqref{eq4h:nil} that
\begin{equation}\label{tri}
 (I-P)\mathbb E_l(I+P)=\mathbb E_l+\mathbb E_l\sum_{\ell(D)<l}P_D+\sum_{\ell(I_D)\leq l\leq\ell(D)}P_D,
\end{equation}
where $D$ ranges over $\mathcal F$.

Let $p_0\leq u\leq v\leq\infty$ and denote by $Q_\rho(x)$ the
standard dyadic cube of side length $\rho$ containing $x$.
Since $\ell(D)<l$ and $D\cap Q_l(x)\neq\varnothing$ imply
$D\subseteq Q_l(x)$, it follows from Step~2 that
\[
 |\mathbb E_l f(x)|+\left|\mathbb E_l\left(\sum_{\ell(D)<l}P_D f\right)(x)\right|\leq\langle f\rangle_{u,Q_l(x)}+l^{-n/u}\left\|\sum_{\ell(D)<l}P_D(f\mathbf1_{Q_l(x)})\right\|_u\lesssim\langle f\rangle_{u,Q_l(x)}.
\]
For $D\in\mathcal F_j$ in the last sum of \eqref{tri},
$2^{-j}\ell(D)\leq l$. Since $1/u'\geq1/p_0'$, for $x\in D$,
it follows from H\"older's inequality that
\[
 |P_D f(x)|\leq2^{j(n/p_0'-\epsilon_0)-jn/u'}\langle f\rangle_{u,D}\leq2^{-j\epsilon_0}\langle f\rangle_{u,D}\leq\left(\frac l{\ell(D)}\right)^{\epsilon_0}\langle f\rangle_{u,D}.
\]
At each scale at most one such cube contains $x$.
Consequently,
\[
 |(I-P)\mathbb E_l(I+P)f(x)|\lesssim\sum_{\rho\geq l}(l/\rho)^{\epsilon_0}\langle f\rangle_{u,Q_\rho(x)}.
\]
By $\ell^u\subseteq\ell^v$, with the usual supremum for
$v=\infty$, we have
\[
 \big\|x\mapsto\langle f\rangle_{u,Q_\rho(x)}\big\|_v=\rho^{-n(1/u-1/v)}\left(\sum_{\substack{D\in\mathcal D_0\\\ell(D)=\rho}}\|f\|_{L^u(D)}^v\right)^{1/v}\leq\rho^{-n(1/u-1/v)}\|f\|_u.
\]
From \eqref{haar}, Minkowski's inequality and the coefficient
estimate with $\lambda=-n(1/u-1/v)$, we conclude that
\begin{align*}
 \|(tL)^ke^{-tL}\|_{L^u\to L^v}
 \lesssim\sum_l|a_l(t,k)|\sum_{\rho\geq l}
 (l/\rho)^{\epsilon_0}\rho^{-n(1/u-1/v)}\lesssim\sum_l|a_l(t,k)|l^{-n(1/u-1/v)}
 \lesssim t^{-\frac n\kappa(\frac1u-\frac1v)}.
\end{align*}
Indeed, writing $\rho=2^rl$, we have
\[
 \sum_{\rho\geq l}(l/\rho)^{\epsilon_0}\rho^{-n(1/u-1/v)}=l^{-n(1/u-1/v)}\sum_{r=0}^\infty2^{-r[\epsilon_0+n(1/u-1/v)]}\lesssim l^{-n(1/u-1/v)}.
\]
The series also defines a bounded extension for $u=v=\infty$
which coincides with the $L^2$ operator on $L^\infty\cap L^2$.
This proves \eqref{global}.

To prove \eqref{ann}, suppose that $f$ is supported in
$3^hQ\setminus3^{h-1}Q$, $h\geq2$, and let $R:=3^h\ell(Q)$.
For $x\in Q$, a nonzero average over $Q_\rho(x)$ requires
$\rho\geq R/9$, since $(3^{h-1}-1)\ell(Q)/2\geq R/9$.
Moreover,
\[
 \langle f\rangle_{u,Q_\rho(x)}\leq(R/\rho)^{n/u}\langle f\rangle_{u,3^hQ\setminus3^{h-1}Q}.
\]
By summation, we find that
\begin{align*}
 \sum_{\rho\geq\max\{l,R/9\}}(l/\rho)^{\epsilon_0}(R/\rho)^{n/u}
 =l^{\epsilon_0}R^{n/u}\sum_{\rho\geq\max\{l,R/9\}}\rho^{-\epsilon_0-n/u}
 \lesssim\frac{l^{\epsilon_0}R^{n/u}}{\max\{l,R\}^{\epsilon_0+n/u}}
 =\min\{(R/l)^{n/u},(l/R)^{\epsilon_0}\}.
\end{align*}
Since $-\beta<-n/u<\epsilon_0<\kappa$, we may apply the
coefficient estimate with $\lambda=-n/u$ and $\lambda=\epsilon_0$.
Thus
\[
 \sum_l|a_l(t,k)|l^{-n/u}\lesssim t^{-n/(\kappa u)},\qquad \sum_l|a_l(t,k)|l^{\epsilon_0}\lesssim t^{\epsilon_0/\kappa}.
\]
Applying these estimates separately in \eqref{haar}, we obtain
\begin{align*}
 \langle(tL)^ke^{-tL}f\rangle_{v,Q}
 &\lesssim\sum_l|a_l(t,k)|\min\{(R/l)^{n/u},(l/R)^{\epsilon_0}\}
 \langle f\rangle_{u,3^hQ\setminus3^{h-1}Q}\\
 &\lesssim\min\{(R/t^{1/\kappa})^{n/u},(t^{1/\kappa}/R)^{\epsilon_0}\}
 \langle f\rangle_{u,3^hQ\setminus3^{h-1}Q}.
\end{align*}
Since
\[
 \min\{r^{n/u},r^{-\epsilon_0}\}\sim\max\{r^n,r^{n/u}\}(1+r)^{-n-\epsilon_0},\qquad r>0,
\]
and $(1+t^{1/\kappa}/\ell(Q))^{n/v}\geq1$, this proves
\eqref{ann} with $\epsilon=\epsilon_0$.
Thus \textup{(A2)} holds for every $k\in\mathbb Z_+$ and
$p_0\leq u\leq v\leq\infty$.

\textbf{Step 4. Lower bound for the iterated commutator.}
For $j\geq j_0$, let $F_j:=M\mathbf1_{E_j}$ and set
\[
 w_j:=1+\frac{F_j+j\mathbf1_{E_j}}{|E_j|},\qquad X_j:=w_j^{-1/a}I_d,\qquad c_j:=\log\max\lf\{1,\frac{F_j}{|E_j|}\r\}.
\]
We claim that
\begin{equation}\label{Aexample}
 [w_j]_{A_1}\lesssim j,\qquad K(X_j,X_j)\sim j^{1/a},\qquad\|c_j\|_{\mathrm{BMO}}\lesssim1.
\end{equation}

Fix a cube $Q$ and set $z_Q:=\operatorname*{ess\,inf}_QF_j>0$.
By the geometric argument in the proof of
Lemma~\ref{eq4bsemigroup}, we obtain that
$M\mathbf1_{E_j\setminus3Q}\lesssim z_Q$ on $Q$.
Since $|E_j\cap3Q|\leq|3Q|z_Q$, it follows from the weak type $(1,1)$
estimate for $M$, that for $s>C_nz_Q$, 
\[
 |\{x\in Q:F_j(x)>s\}|\leq|\{M\mathbf1_{E_j\cap3Q}>s/2\}|\lesssim s^{-1}|E_j\cap3Q|\lesssim s^{-1}z_Q|Q|.
\]
For $0<s\leq C_nz_Q$, we have
\[
 |\{x\in Q:F_j(x)>s\}|
 \leq|Q|\leq C_ns^{-1}z_Q|Q|.
\]
Thus, for every $s>0$,
\[
 |\{x\in Q:F_j(x)>s\}|\lesssim s^{-1}z_Q|Q|.
\]
 Since $F_j\leq1$ and $\log(1/|E_j|)\sim j$ by
\eqref{mass}, we obtain
\begin{align*}
 \fint_QF_j(x)\,dx
 =\int_0^1\frac{|\{x\in Q:F_j(x)>s\}|}{|Q|}\,ds
 \lesssim|E_j|+z_Q\int_{|E_j|}^1\frac{ds}{s}
 \lesssim|E_j|+jz_Q.
\end{align*}
Similarly,
\[
 \fint_Q\log\frac{F_j(x)}{z_Q}\,dx=\int_1^\infty\frac{|\{x\in Q:F_j(x)>sz_Q\}|}{|Q|}\,\frac{ds}{s}\lesssim\int_1^\infty\frac{ds}{s^2}=1.
\]
By $|Q\cap E_j|\leq z_Q|Q|$, we find that
\[
 \fint_Qw_j=1+\frac1{|E_j|}\fint_QF_j+\frac{j|Q\cap E_j|}{|E_j||Q|}\lesssim j\left(1+\frac{z_Q}{|E_j|}\right)\leq j\operatorname*{ess\,inf}_Qw_j.
\]
Moreover, since $s\mapsto(s-\log|E_j|)_+$ is Lipschitz
with constant one, we have
\[
 \fint_Q|c_j-(c_j)_Q|\leq2\fint_Q\left|c_j-\log\max\{1,z_Q/|E_j|\}\right|\leq2\fint_Q\log(F_j/z_Q)\lesssim1.
\]
Thus $[w_j]_{A_1}\lesssim j$ and
$\|c_j\|_{\mathrm{BMO}}\lesssim1$.
By \eqref{mixed}, we obtain
\[
 K(X_j,X_j)=\sup_Q\left(\fint_Qw_j\right)^{1/a}\left(\fint_Qw_j^{-b/a}\right)^{1/b}\leq[w_j]_{A_1}^{1/a}\lesssim j^{1/a}.
\]

For the reverse inequality, let
\[
 \widehat J_j=[2^j,2^j+2)\times[0,2)^{n-1},\qquad A_j:=[2^j+3/2,2^j+2)\times[0,1)^{n-1}.
\]
Every cube meeting both $A_j$ and $E_j$ has side length at
least $1/2$. Hence $F_j\leq2^n|E_j|$ on $A_j$, so
$w_j\sim1$ and $|c_j|\lesssim1$ there.
Since $E_j,A_j\subseteq\widehat J_j$, we have
\[
 \fint_{\widehat J_j}w_j\geq2^{-n}j,\qquad \fint_{\widehat J_j}w_j^{-b/a}\gtrsim\frac{|A_j|}{|\widehat J_j|}=2^{-n-1}.
\]
Taking $Q=\widehat J_j$ in \eqref{mixed}, we obtain
$K(X_j,X_j)\gtrsim j^{1/a}$. This proves \eqref{Aexample}.

Set $f_j:=\sum_{D\in\mathcal F_j}h_{I_D}$.
Since $|f_j|=\mathbf1_{E_j}$ and $F_j=1$ almost everywhere
on $E_j$, we have
\begin{equation}\label{eq4h:input}
 \|f_je_1\|_{L^p(X_j^p)}=\left(1+\frac{1+j}{|E_j|}\right)^{-1/a}|E_j|^{1/p}\sim j^{-1/a}|E_j|^{1/a+1/p}=j^{-1/a}|E_j|^{1/p_0}.
\end{equation}
By \eqref{eq4h:nil} and the expansion in Step~3, we have
$Pe^{-tL_0}P=0$. Since
\[
 e^{-tL_0}f_j=\sum_{D\in\mathcal F_j}e^{-t/\ell(I_D)^\kappa}h_{I_D},
\]
the functions $e^{-tL_0}f_j$ and $Pe^{-tL_0}f_j$ are supported
in $E_j$ and $J_j$, respectively. It follows that
\[
 \mathbf1_{A_j}e^{-tL}f_j=\mathbf1_{A_j}(I-P)e^{-tL_0}(I+P)f_j=\mathbf1_{A_j}e^{-tL_0}Pf_j.
\]
By the disjointness of the selected cubes, we obtain
\[
 Pf_j=2^{j(n/p_0'-\epsilon_0)}\sum_{D\in\mathcal F_j}\frac{|I_D|}{|D|}\mathbf1_D\geq0,\qquad \int_{\mathbb R^n}Pf_j=2^{j(n/p_0'-\epsilon_0)}|E_j|.
\]
For $x\in A_j$, the dyadic cube $Q_l(x)$ is disjoint from
$J_j$ for $l\leq1$ and contains $\widehat J_j$ for $l\geq2$.
Consequently,
\[
 \mathbb E_l(Pf_j)(x)=\mathbf1_{\{l\geq2\}}l^{-n}2^{j(n/p_0'-\epsilon_0)}|E_j|.
\]
Since $a_l(t,0)\geq0$, by direct integration, we have
\[
 \frac1{\Gamma(\alpha/\kappa)}\int_0^\infty t^{\alpha/\kappa}a_l(t,0)\,\frac{dt}{t}=(2l)^\alpha-l^\alpha=(2^\alpha-1)l^\alpha.
\]
Testing \eqref{eq1power} against nonnegative bounded functions
supported in $A_j$ and applying Tonelli's theorem, for almost
every $x\in A_j$, we obtain
\begin{align*}
 L^{-\alpha/\kappa}f_j(x)
 &=(2^\alpha-1)\sum_{l\in2^{\mathbb Z}}l^\alpha\mathbb E_l(Pf_j)(x)\\
 &=(2^\alpha-1)2^{j(n/p_0'-\epsilon_0)}|E_j|
 \sum_{r=1}^\infty2^{-r(n-\alpha)}\\
 &\sim |E_j|^{-1/p_0'}|E_j|
 =|E_j|^{1/p_0}.
\end{align*}
Here we used \eqref{mass} and $0<\alpha<n$.
In particular, the series converges absolutely on $A_j$.

For each $j$, $c_j$ is bounded and equals $\log(1/|E_j|)$
almost everywhere on $E_j$. Since $f_j$ is supported in $E_j$,
it follows that
\[
 c_j^if_j=\left[\log(1/|E_j|)\right]^if_j,\qquad 0\leq i\leq m.
\]
From \eqref{eq1ad} and the binomial formula, for almost every
$x\in A_j$, we deduce that
\[
 (L^{-\alpha/\kappa})_{c_j}^m f_j(x)=[c_j(x)-\log(1/|E_j|)]^mL^{-\alpha/\kappa}f_j(x).
\]
By $\log(1/|E_j|)\sim j$ and $|c_j|\lesssim1$ on $A_j$,
for all sufficiently large $j$, we obtain
\[
 |(L^{-\alpha/\kappa})_{c_j}^m f_j(x)|\gtrsim j^m|E_j|^{1/p_0}\qquad\text{for a.e. }x\in A_j.
\]
By $|A_j|=1/2$ and $w_j\sim1$ on $A_j$, we have
\[
 \|(L^{-\alpha/\kappa})_{c_j}^m(f_je_1)\|_{L^q(X_j^q)}\geq\left(\int_{A_j}w_j^{-q/a}|(L^{-\alpha/\kappa})_{c_j}^m f_j|^q\right)^{1/q}\gtrsim j^m|E_j|^{1/p_0}.
\]
Combining this with \eqref{Aexample} and \eqref{eq4h:input},
we conclude that
\[
 \frac{\|(L^{-\alpha/\kappa})_{c_j}^m(f_je_1)\|_{L^q(X_j^q)}}{\|f_je_1\|_{L^p(X_j^p)}}\gtrsim\frac{j^m|E_j|^{1/p_0}}{j^{-1/a}|E_j|^{1/p_0}}=j^{m+1/a}\sim K(X_j,X_j)^{1+ma}=[X_j^b]_{A_{a',b}}^{(1+ma)/b}.
\]
Since $L$ is fixed and
$\sup_{j\geq j_0}\|c_j\|_{\mathrm{BMO}}<\infty$,
letting $j\to\infty$ proves the sharpness of \eqref{comsharp}
for $1<p_0\leq2$. Taking $U=V=X_j$ in \eqref{bloom} also
proves the sharpness of the exponent $ma$ of $K(U,U)$ with
the power of $K(V,V)$ fixed at one.
Together with Step~1, this completes the proof.
\end{proof}

\smallskip

{\bf Acknowledgements.}
The authors used ChatGPT to explore proof strategies, assist in drafting
and checking parts of the proofs, and improve the English presentation of the manuscript. All
mathematical arguments and proofs in the final manuscript were checked and written by the au-
thors. The authors take full responsibility for the mathematical content of this article.

\textbf{Data Availability.}
Data sharing is not applicable to this article as no datasets were generated or analysed during
the current study.

\textbf{Declarations.}
The authors declare that they have no conflict of interest.





\bigskip

\noindent Xiong Liu, School of Mathematics and Physics,
Lanzhou Jiaotong University, Lanzhou 730070, P. R. China

\medskip

\noindent
Wenhua Wang, School of Mathematical Sciences, Nankai University,
Tianjin 300071, P. R. China

\medskip

\smallskip

\noindent{E-mails}:\\
\texttt{liuxiong@lzjtu.edu.cn} (Xiong Liu)  \\
\texttt{whwangmath@whu.edu.cn} (Wenhua Wang)
\bigskip \medskip

\end{document}